\UseRawInputEncoding
\documentclass[12pt]{amsart}
\usepackage[T1]{fontenc}
\usepackage{lmodern}
\usepackage[margin=1in]{geometry}
\usepackage{amsmath,amssymb,amsthm,mathtools}
\usepackage{microtype}
\usepackage{float}
\usepackage{tikz}
\usetikzlibrary{arrows.meta,decorations.markings}
\definecolor{pathblue}{HTML}{245579}
\definecolor{markedrust}{HTML}{A0441F}
\tikzset{
  lattice cube/.style={x={(1.65cm,-.60cm)},y={(-2.55cm,-.87cm)},
    z={(0cm,1.69cm)},line cap=round,line join=round,font=\small},
  cube edge/.style={draw=black!38,line width=.55pt},
  step arrow/.style={postaction={decorate},decoration={markings,
    mark=at position .55 with {\arrow{Stealth[length=4.8pt,width=4.6pt]}}}},
  path step/.style={draw=pathblue,line width=1.35pt,step arrow},
  marked step/.style={draw=markedrust,line width=1.6pt,step arrow}
}
\newcommand{\latticecorners}{%
  \coordinate (O) at (0,0,0); \coordinate (A) at (1,0,0);
  \coordinate (B) at (0,1,0); \coordinate (C) at (0,0,1);
  \coordinate (AB) at (1,1,0); \coordinate (AC) at (1,0,1);
  \coordinate (BC) at (0,1,1); \coordinate (D) at (1,1,1);}
\usepackage[colorlinks=true,linkcolor=blue,citecolor=blue,urlcolor=blue]{hyperref}
\hypersetup{pdftitle={The scalar von Neumann inequality for three commuting contractions}}
\makeatletter
\renewcommand\section{\@startsection{section}{1}{\z@}%
  {-3.2ex \@plus -1ex \@minus -.2ex}{1.6ex \@plus .2ex}%
  {\normalfont\large\bfseries\centering}}
\renewcommand\subsection{\@startsection{subsection}{2}{\z@}%
  {-2.5ex \@plus -.6ex \@minus -.2ex}{1ex \@plus .2ex}%
  {\normalfont\normalsize\bfseries}}
\makeatother
\theoremstyle{plain}
\newtheorem{theorem}{Theorem}
\newtheorem{proposition}{Proposition}
\newtheorem{lemma}{Lemma}
\newtheorem{intermediatelemma}{Lemma}

\newtheorem{claim}{Claim}[lemma]

\theoremstyle{definition}
\newtheorem{example}{Example}
\newtheorem{question}{Question}
\newcommand{\D}{\mathbb D}
\newcommand{\T}{\mathbb T}
\newcommand{\N}{\mathbb N}
\newcommand{\norm}[1]{\left\lVert#1\right\rVert}
\DeclareMathOperator{\supp}{supp}
\allowdisplaybreaks[2]
\title[Von Neumann Inequality for Commuting Triples]{Von Neumann Inequality Cannot Hold Up to a Universal Constant for Commuting Triples}
\author{Samya Kumar Ray}
\address{The Institute of Mathematical Sciences, 4th Cross Street, CIT Campus, Tharamani, Chennai, Tamil Nadu 600113, India and Homi Bhabha National Institute, Training School Complex, Anushakti Nagar, Mumbai 400094, India}
\email{samya@imsc.res.in}

\date{}
\begin{document}
\maketitle
\begin{abstract}
We show that for all $n\geq 2$, there exist a commuting tuple of nilpotent contractions $(T_1,T_2,T_3)$ on a finite-dimensional Hilbert space and a complex polynomial $P$ in three variables such that \[\frac{\|P(T_1,T_2,T_3)\|}{\|P\|_{\infty,\mathbb D^3}}\geq \frac{\sqrt n}{12e^{3/2}}.\] This shows that the von Neumann inequality for three commuting contractions cannot hold up to a finite constant which is independent of the choice of the commuting tuple and the polynomial. In other words, there does not exist any finite positive constant $K$ such that the tridisc is a $K$-spectral set for all commuting triples of contractions on a Hilbert space.
\end{abstract}

\section{Introduction}
Let $\mathbb{C}[z_1,\ldots,z_n]$ denote the space of all complex
polynomials in $n$-variables, and let $\mathbb{D}^n$ denote the 
open unit polydisc in $\mathbb{C}^n$. Suppose $\mathcal H$ is a 
complex Hilbert space. For any contraction $T$ on $\mathcal H$, 
the von Neumann inequality \cite{vN} states that
\[
 \|P(T)\|_{\mathcal H\to\mathcal H}
 \leq \|P\|_{\infty,\mathbb{D}}
 \qquad \text{for all } P\in\mathbb{C}[z],
\]
where, for a bounded function $f:\mathbb{D}^n\to\mathbb{C}$, $ \|f\|_{\infty,\mathbb D^n}:=\sup\{|f(x)|:x\in \mathbb D^n\}$
denotes its supremum norm. This inequality is one of the fundamental tools in operator theory 
and has inspired considerable amount of research over the past several decades 
(see \cite{Paulsen,SzNagyFoias}). Von Neumann's original proof was 
based on an elegant application of function theory \cite{vN}. A modern approach 
to proving the von Neumann inequality is via dilation theory, which 
asserts that every contraction $T$ on $\mathcal H$ admits a unitary 
dilation \cite[Theorem~I]{SzNagy1953}, \cite[Chapter~I]{SzNagyFoias}. A generalization of the von Neumann inequality to pairs of commuting 
contractions, namely
\[
 \|P(T_1,T_2)\|_{\mathcal H\to\mathcal H}
 \leq \|P\|_{\infty,\mathbb{D}^2}
 \qquad \text{for all } P\in\mathbb{C}[z_1,z_2],
\]
follows from a deep theorem of And\^o \cite{Ando}, which established 
that every commuting pair of contractions on a complex Hilbert space 
admits a commuting unitary dilation.

However, the natural multivariate generalization of the von Neumann inequality fails in general for three or more commuting contractions. In 1974, Varopoulos \cite{Varopoulos} used probabilistic methods together with the metric theory of tensor products to show that the inequality does not extend to an arbitrary number of commuting contractions. At the end of the same paper, he, along with Kaijser, gave a concrete example of commuting tuple of contractions $(T_1,T_2,T_3)$ on a five-dimensional complex Hilbert space and a homogeneous polynomial $P$ of degree two such that
\[
 \|P(T_1,T_2,T_3)\|>\|P\|_{\infty,\mathbb{D}^3}.
\]
For further discussions of the von Neumann inequality, its multivariate extensions and counterexamples, we refer the reader to \cite{Paulsen,PisierSimilarity,SzNagyFoias}.

In this context, the following question is natural to ask.
\begin{question}\label{ques:finite-constant}
Does there exist a finite constant $C>0$ such that
\begin{equation}\label{eq:question}
 \|P(T_1,T_2,T_3)\|\le C\|P\|_{\infty,\D^3}
\end{equation} for all commuting triples of contractions $(T_1,T_2,T_3)$ on a complex Hilbert space and every scalar polynomial $P$ in $3$ variables?
\end{question}
This question is discussed in Paulsen's book \cite[p.~64]{Paulsen} and also in Pisier's book \cite[Chapter~1]{PisierSimilarity}. To approach this problem, it is natural to consider the following constants. 

For $n\in\mathbb N$, let us denote the set of all 
$n$-tuples $\mathbf{T}=(T_1,\ldots,T_n)$ of commuting contractions 
on some Hilbert space $\mathcal H$ by $\mathcal C_n$. Let $\mathbb C_k[z_1,\ldots,z_n]$ denote the space of complex polynomials of total degree at most $k$. For a fixed $k\in\mathbb N$, define 
(see \cite{Var76} and \cite[p.~24]{PisierSimilarity})
\[
 C_k(n):=\sup\left\{\|P(\mathbf{T})\|:
 \|P\|_{\infty,\mathbb D^n}\leq 1,\ 
 P\in\mathbb C_k[z_1,\ldots,z_n],\ 
 \mathbf{T}\in\mathcal C_n\right\},
\]
and let $C(n)$ denote $\lim_{k\to\infty}C_k(n)$. Several results are known about the behaviour of these constants. Due to the explicit counterexample to the von Neumann inequality in three
variables \cite{Varopoulos}, as discussed earlier, we have $C_2(3)>1$. From the von Neumann inequality and its 
generalization due to And\^o, it follows that $C(1)=C(2)=1$.
In \cite{Var76}, Varopoulos shows that $ K_G^{\mathbb C}\leq \lim_{n\to\infty}C_2(n)
 \leq 2K_G^{\mathbb C},$
where $K_G^{\mathbb C}$ is the complex Grothendieck constant. In joint work with Gupta \cite[p.~2615]{GuptaRay}, the author improved the lower bound by showing that
\[
 \lim_{n\to\infty}C_2(n)\geq 1.118 K_G^{\mathbb C}.
\]
For a fixed $k\geq 3$, the estimates of Dixon \cite[Theorem~1.2]{Dixon} for homogeneous polynomials yield positive constants $A_k$ and $B_k$, independent of $n$, such that
\[
 A_k n^{\frac12\lfloor (k-1)/2\rfloor}
 \leq C_k(n)\leq B_k n^{(k-2)/2}.
\]
We also refer the reader to the related work of Mantero and Tonge \cite{ManteroTonge}. Galicer, Muro and Sevilla-Peris \cite[Theorem~1.1(i)]{GMS} established the sharp order of growth for homogeneous polynomials of degree $k$. In our notation, for $k\geq 3$, we have
\[
 C_k(n)\asymp_{k} n^{(k-2)/2}
\] as $n\to\infty$.

In the notation of \cite[Chapter~1]{PisierSimilarity}, Question~\ref{ques:finite-constant} asks whether $C(3)$ is finite. The above estimates concern fixed $k$ and varying $n$. To answer Question~\ref{ques:finite-constant} negatively, we need to show that $C_k(3)$ is unbounded as $k\to\infty$.  Let $C_k^{\mathrm{hom}}(n)$ denote the constant defined in the same way as $C_k(n)$, but with the supremum restricted to homogeneous polynomials of degree $k$. Hartz \cite[Theorem~1.1]{Hartz} proved that for each $n\geq 3$, there exists a constant $D_n>0$ such that
\[
 C_k^{\mathrm{hom}}(n)\leq D_n(\log(k+1))^{n-3},\qquad\text{where }k\geq 1.
\]
In particular, $\sup_{k\geq 1}C_k^{\mathrm{hom}}(3)<\infty$. For arbitrary polynomials of degree at most $k$, Hartz \cite[Proposition~3.1]{Hartz} obtained
\[
 C_k(n)\leq E_n(\log(k+1))^{n-2},
\]
where $n\geq 2$, $k\geq 1$ and $E_n>0$ depends only on $n$. In particular, $C_k(3)\leq E_3\log(k+1)$ for all $k\geq 1$. However, since Hartz's bound for arbitrary polynomials depends on the degree $k$, it still does not resolve Question~\ref{ques:finite-constant}.

In this article, we completely settle Question~\ref{ques:finite-constant}. In particular, we prove the following theorem.
\begin{theorem}\label{thm:main}
For each integer $n\ge2$, there exist a polynomial $P_n\in\mathbb C[z_1,z_2,z_3]$ and $\mathbf{T}=(T_1,T_2,T_3)\in\mathcal C_3$ on a finite-dimensional Hilbert space such that
\begin{equation}\label{eq:result}
 \|P_n\|_{\infty,\D^3}\le1,\qquad
 \|P_n(T_1,T_2,T_3)\|\ge \frac{\sqrt n}{12e^{3/2}}.
\end{equation}
The triple is jointly nilpotent and $\deg P_n\le 6\cdot4^{n^3-1}+3$. In particular, the inequality \eqref{eq:question} fails for every finite constant $C$.
\end{theorem}
The above theorem implies that there exists an absolute constant $c>0$
such that $C_k(3)\geq c(\log k)^{1/6}$ for all
sufficiently large $k$.

\subsection{Methodology:} Our construction uses block operators of Foguel type associated with a commuting weighted multishift. Hartz \cite[Theorem~1.1]{HartzWeightedShifts} proved that commuting contractive multivariable weighted shifts with strictly positive weights admit a commuting unitary dilation and hence satisfy the von Neumann inequality. In \cite[Propositions~3.9 and~3.10]{Hartz}, he also obtained von Neumann-type inequalities for certain commuting tuples of Foguel--Hankel operators. In our construction, the scaled unilateral shifts appearing in \cite[Proposition~3.9]{Hartz} are replaced by the corresponding coordinate weighted shifts of a truncated scalar-valued weighted multishift, and the usual Hankel blocks are replaced and adjusted carefully to obtain the required commutativity. In particular, to construct $\mathbf{T}=(T_1,T_2,T_3)$ as in Theorem 1, we start with a truncated commuting scalar-valued weighted multishift $\mathbf{A}=(A_1,A_2,A_3)$ on $H=\ell^2(\Lambda)$, where $\Lambda=\{0,\ldots,L\}^3$ and $L=2\cdot4^{n^3-1}+1$. Our Foguel-type block operators defined on $H\oplus H$ are
\[
 T_j=\begin{pmatrix}A_j&0\\ GA_j-A_j^*G&A_j^*\end{pmatrix},
 \qquad 1\le j\le3,
\]
for an operator $G$ on $H$. Note that we have \[
 T_j=
 \begin{pmatrix}I&0\\G&I\end{pmatrix}
 \begin{pmatrix}A_j&0\\0&A_j^*\end{pmatrix}
 \begin{pmatrix}I&0\\G&I\end{pmatrix}^{-1}.
\]
This ensures the commutativity of $(T_1,T_2,T_3)$. Till now $G$ does not play any role. Now we investigate the functional calculus for $\mathbf T.$

\subsubsection*{Functional calculus for $\mathbf{T}$ and evaluation on vectors}
Write
$V=\left(\begin{smallmatrix}I&0\\G&I\end{smallmatrix}\right)$ and
$\mathbf{A}^*=(A_1^*,A_2^*,A_3^*)$. We have, for every polynomial $P$,
\[
\begin{aligned}
 P(\mathbf{T})
 &=V\begin{pmatrix}
      P(\mathbf{A})&0\\
      0&P(\mathbf{A}^*)
    \end{pmatrix}V^{-1}\\
 &=\begin{pmatrix}
      P(\mathbf{A})&0\\
      GP(\mathbf{A})-P(\mathbf{A}^*)G&P(\mathbf{A}^*)
    \end{pmatrix}.
\end{aligned}
\]
Let $(\delta_p)_{p\in\Lambda}$ denote the standard orthonormal basis of
$H=\ell^2(\Lambda)$. Denote the origin by $0=(0,0,0)$.
For $x=(\delta_0,0)$, we obtain
\[
 P(\mathbf{T})x=
 \begin{pmatrix}
  P(\mathbf{A})\delta_0\\
  GP(\mathbf{A})\delta_0-P(\mathbf{A}^*)G\delta_0
 \end{pmatrix}.
\]
If we can impose the condition $G\delta_0=0$, the term
$P(\mathbf{A}^*)G\delta_0$ vanishes.  Therefore, taking $y=(0,\delta_0)$ gives
\[
\langle P(\mathbf{T})x,y\rangle
 =\langle GP(\mathbf{A})\delta_0,\delta_0\rangle.
\]
Since $\mathbf{A}$ is a commuting weighted multishift truncated to $\Lambda$,
for each $\mu\in\Lambda$ there is a scalar $\lambda_\mu$ such that
$\mathbf{A}^\mu\delta_0=\lambda_\mu\delta_\mu$, while
$\mathbf{A}^\mu\delta_0=0$ for $\mu\notin\Lambda$. Thus, if
$P(z)=\sum_\mu c_\mu z^\mu$, then
\[
 P(\mathbf{A})\delta_0=\sum_{\mu\in\Lambda}c_\mu\lambda_\mu\delta_\mu,
 \qquad
 \langle P(\mathbf{T})x,y\rangle
 =\sum_{\mu\in\Lambda}c_\mu\lambda_\mu G_{0,\mu},
\]
where $G_{0,\mu}=\langle G\delta_\mu,\delta_0\rangle$.
Hence, by prescribing the $0$-th row of $G$, we can select which
coefficients of $P$ contribute to the sum above. The main difficulty
is to choose the weights of $\mathbf{A}$ and the remaining entries of $G$,
subject to the condition $G\delta_0=0$, so that each $T_j$ is a contraction. We now turn to the choice of our polynomial and will \textit{return} to the construction of $G$ later.

Write $[z^\mu]P$ for the coefficient of $z^\mu$ in $P$. Our aim is to choose
$n^3$ distinct exponents $\nu_{abc}\in\Lambda$, $0\leq a,b,c<n$, such that
the functional
\[
 \mathcal L_n(P)=\sum_{a,b,c=0}^{n-1}[z^{\nu_{abc}}]P
 \qquad\text{satisfies}\qquad
 \|\mathcal L_n\|\asymp n^{3/2}
\]
and admits the representation
$\langle P(\mathbf{T})x,y\rangle=(12n)^{-1}\mathcal L_n(P)$.
By Lemma~\ref{lem:rank-bijection}, these $n^3$ exponents are distinct
and belong to $\Lambda$. Also we need to choose $\mathbf{A}$ and $G$ so that the $T_j$ are contractions. We will come back to this task of making $T_j$ contraction \textit{later}.
For the above choice of polynomials $P_n$ and $\gamma_n$ which will be obtained in step~(1) below, the computation of
$\mathcal L_n(P_n)$ and the fact that $x$ and $y$ are unit vectors give
\[
 \begin{aligned}
 \|P_n(\mathbf{T})\|
 &\geq|\langle P_n(\mathbf{T})x,y\rangle|
 =\frac{|\mathcal L_n(P_n)|}{12n}\\
 &=\frac{n^3}{12n}\gamma_n^3
 =\frac{\sqrt n}{12}\left(1-\frac1n\right)^{3(n-1)/2}
 \geq\frac{\sqrt n}{12e^{3/2}}.
 \end{aligned}
\]
This completes the proof of Theorem \eqref{thm:main}.

Let us now first discuss a little bit about the intuition behind the construction of the polynomials with the prescribed properties we discussed above.
By the Cauchy--Schwarz inequality and Parseval's identity on $\T^3$,
$|\mathcal L_n(P)|\leq n^{3/2}\|P\|_{\infty,\D^3}$.
We seek a polynomial $P_n$ with $\|P_n\|_{\infty,\D^3}\leq1$ for which
$|\mathcal L_n(P_n)|\gtrsim n^{3/2}$. This leads us to adapt the
Rudin--Shapiro construction \cite[p.~856]{Rudin1959} to the setting of
the von Neumann inequality discussed in Pisier's book
\cite[Chapter~1]{PisierSimilarity}.

The proof proceeds in two steps.

\begin{enumerate}
\item \emph{Construction of the polynomial.}
We use the following weighted Rudin--Shapiro iteration. Let
$f_0,\ldots,f_{n-1}$ be trigonometric polynomials on $\T^3$ with
$\|f_k\|_{\infty,\T^3}\leq1$, and let $\rho,\sigma>0$ satisfy
$\rho^2+\sigma^2=1$. Starting with $U_0=0$ and $V_0=1$, set
\[
 \begin{aligned}
 U_{k+1}&=\rho U_k+\sigma f_kV_k,\\
 V_{k+1}&=\rho V_k-\sigma\overline{f_k}U_k
 \end{aligned}
 ,\qquad\text{where }0\leq k<n.
\]
On $\T^3$ we have
\[
 |U_{k+1}|^2+|V_{k+1}|^2
 =(\rho^2+\sigma^2|f_k|^2)(|U_k|^2+|V_k|^2)
 \leq |U_k|^2+|V_k|^2.
\]
Thus $\|U_n\|_{\infty,\T^3}\leq1$. We write
$\mathcal R(f_0,\ldots,f_{n-1})=U_n$. This is the $(1,2)$ entry of
the matrix product in Section~\ref{sec:polynomial} for the weights chosen below.

One can see that \begin{equation}\label{eq:iterateUn}
U_n=\sigma\rho^{n-1}\sum_{k=0}^{n-1}f_k
+\text{higher-order terms}.
\end{equation}Since $\|U_n\|_{\infty,\mathbb T^3}\leq 1$, we want to choose $\rho$ and $\sigma$ in such a way that $\sigma\rho^{n-1}$ is maximized under the constraint $\rho^2+\sigma^2=1.$ One can see that $\sigma^2=1/n$ will do the job. With this choice,
\[
 \gamma_n:=\sigma\rho^{n-1}
 =\frac1{\sqrt n}\left(1-\frac1n\right)^{(n-1)/2}
 \geq\frac{e^{-1/2}}{\sqrt n}.
\]
Now we iterate the above process to obtain our desired polynomial $P_n.$ Let $F_{a,b,c}(z)=z^{\nu_{abc}}$, where $0\leq a,b,c<n$.
Then we define
\[
 \begin{aligned}
 F_{a,b}&=\mathcal R(F_{a,b,0},\ldots,F_{a,b,n-1}),\\
 F_a&=\mathcal R(F_{a,0},\ldots,F_{a,n-1}),\\
 P_n&=\mathcal R(F_0,\ldots,F_{n-1}).
 \end{aligned}
\]
In particular, $\|P_n\|_{\infty,\T^3}\leq1$. Moreover, by \eqref{eq:iterateUn} we obtain
\[
 P_n(z)=\gamma_n^3\sum_{a,b,c=0}^{n-1}z^{\nu_{abc}}+R_n(z),
\]
where $R_n$ is the sum of the higher-order terms and satisfies $[z^{\nu_{abc}}]R_n=0$ for every $a,b,c$ (Lemma~\ref{lem:coefficients}). Clearly, we obtain
\[
 |\mathcal L_n(P_n)|=n^3\gamma_n^3
 =n^{3/2}\left(1-\frac1n\right)^{3(n-1)/2}
 \geq e^{-3/2}n^{3/2}.
\]
We also need to ensure that the conjugates in the iteration introduce
no negative powers in $P_n$. The choice of exponents $\nu_{abc}$ also plays a crucial role here.
Thus $P_n$ is an analytic polynomial and
$\|P_n\|_{\infty,\D^3}=\|P_n\|_{\infty,\T^3}\leq1$
(Lemma~\ref{lem:support}).

\item \emph{Construction of the contractions.}
Put $d=1/(12n)$ and write $s=(a,b,c)$ and $\nu_s=\nu_{abc}$.
Recall that for $\mu\in\Lambda$, we have
$\mathbf{A}^\mu\delta_0=\lambda_\mu\delta_\mu$, where $\lambda_\mu$
is the product of the weights along a path from $0$ to $\mu$.
Since the $A_j$ commute, this product is independent of the path.
To obtain $\langle P(\mathbf T)x,y\rangle=d\mathcal L_n(P)$, it suffices
to impose
\[
 G\delta_0=0,\qquad
 \lambda_\mu G_{0,\mu}=
 \begin{cases}
 d,&\mu=\nu_s\text{ for some }s,\\
 0,&\text{otherwise}.
 \end{cases}
\]
Write $B_j=GA_j-A_j^*G$. \textit{We choose $G$ so that the two terms cancel
in all but at most one entry of each row and each column of $B_j$.}

Let $w\colon\Lambda\to(0,1]$ be nonincreasing in each coordinate,
with $w(0)=1$. Writing $e_j$ for the $j$th coordinate vector, set
\[
 A_j\delta_p=a_p^{(j)}\delta_{p+e_j},\qquad
 a_p^{(j)}=\sqrt{\frac{w(p+e_j)}{w(p)}},\quad\text{where }p,p+e_j\in\Lambda,
\]
and put $A_j\delta_p=0$ if $p+e_j\notin\Lambda$. With this  $(A_1,A_2,A_3)$ becomes a commuting triple of
contractions (see Lemma~\ref{lem:commuting-shifts}). In particular,
\[
 \lambda_p=\sqrt{w(p)},\qquad a_p^{(j)}=\frac{\lambda_{p+e_j}}{\lambda_p}
 ,\quad\text{where }p,p+e_j\in\Lambda.
\]
For $p,q\in\Lambda$ with $p+e_j,q+e_j\in\Lambda$, we obtain
\[
 \begin{aligned}
 (B_j)_{q,p}
 &=a_p^{(j)}G_{q,p+e_j}-a_q^{(j)}G_{q+e_j,p}\\
 &=\frac{\lambda_q\lambda_{p+e_j}G_{q,p+e_j}
          -\lambda_p\lambda_{q+e_j}G_{q+e_j,p}}{\lambda_p\lambda_q}.
 \end{aligned}
\]
This suggests putting $M_{q,p}=\lambda_q\lambda_pG_{q,p}$ for
$p,q\in\Lambda$ and extending $M$ by zero outside $\Lambda\times\Lambda$.
Then for all $p,q\in\Lambda$ we have
\[
 (B_j)_{q,p}=\frac{M_{q,p+e_j}-M_{q+e_j,p}}{\lambda_p\lambda_q}.
\]
In particular,
\[
 (B_j)_{q,p}=0\quad\Longleftrightarrow\quad
 M_{q,p+e_j}=M_{q+e_j,p}.
\]
 We set
\[
 M_{q,p}=0\qquad\text{if }p+q\ne\nu_s\text{ for every }s\in I_n^3.
\]
Since $\lambda_0=1$, the conditions on the $0$-th column and the $0$-th
row of $G$ become
\[
 M_{q,0}=0,\qquad
 M_{0,p}=
 \begin{cases}
 d,&p=\nu_s\text{ for some }s\in I_n^3,\\
 0,&\text{otherwise}.
 \end{cases}
\]

It remains to consider $p+q+e_j=\nu_s$. For fixed $s$, the entries
of $M$ whose indices sum to $\nu_s$ are precisely $M_{\nu_s-p,p}$
with $p\in[0,\nu_s]=\{p\in\Lambda:p_i\leq\nu_{s,i},\ 1\leq i\leq3\}$.
We normalize these entries by setting
\[
 \phi_s(p)=\frac{1}{d}M_{\nu_s-p,p},\qquad\text{where }p\in[0,\nu_s].
\]
The prescribed column and row give $\phi_s(0)=0$ and
$\phi_s(\nu_s)=1$, respectively. If $p,p+e_j\in[0,\nu_s]$ and
$q=\nu_s-p-e_j$, then 
\[
 (B_j)_{q,p}
 =\frac{d}{\sqrt{w(p)w(q)}}\bigl(\phi_s(p+e_j)-\phi_s(p)\bigr).
\]
Along any increasing path from $0$ to $\nu_s$ with steps in
$\{e_1,e_2,e_3\}$, the successive differences of $\phi_s$ sum to $1$.
Thus $\phi_s$ must change at least once. Our interpolation problem
is to find, for each $s\in I_n^3$, a function
\[
 \phi_s\colon[0,\nu_s]\longrightarrow\{0,1\},\qquad
 \phi_s(0)=0,\quad \phi_s(\nu_s)=1,
\]
which changes its value exactly once along every such path.

Since every edge of $[0,\nu_s]$ lies on such a path, any change is
from $0$ to $1$. We say that an edge is \emph{marked} in $[0,\nu_s]$
if $\phi_s$ changes along it. We have two objectives in choosing these edges.

\begin{enumerate}
\renewcommand{\labelenumii}{(\roman{enumii})}
\item \emph{Sparsity of $B_j$.}
Each marked edge $p\longrightarrow p+e_j$ in $[0,\nu_s]$ gives a
nonzero entry of $B_j$ in column $p$ and row $q=\nu_s-p-e_j$.
As $s$ varies, we want each column and each row of $B_j$ to contain
at most one such entry.

\item \emph{Contractivity of $T_j$.}
Under this sparsity condition, the contractivity of $T_j$ reduces to
that of the $2\times2$ matrices
\[
 \begin{pmatrix}
 a_p^{(j)}&0\\[2pt]
 d/\sqrt{w(p)w(q)}&a_q^{(j)}
 \end{pmatrix}
\]
associated with the marked edges, where $q=\nu_s-p-e_j$ and
$\phi_s(p+e_j)-\phi_s(p)=1$ (see the proof of
Lemma~\ref{lem:contractions}). Since $0\leq a_p^{(j)},a_q^{(j)}\leq1$,
such a matrix is a contraction if and only if
\[
 \frac{d^2}{w(p)w(q)}
 \leq\bigl(1-(a_p^{(j)})^2\bigr)\bigl(1-(a_q^{(j)})^2\bigr),
\]
or, equivalently,
\[
 \bigl(w(p)-w(p+e_j)\bigr)\bigl(w(q)-w(q+e_j)\bigr)\geq d^2.
\]
A convenient sufficient condition is that $w$ decrease by at least
$d$ along each of the two corresponding edges, that is,
\[
 w(p)-w(p+e_j)\geq d,\qquad w(q)-w(q+e_j)\geq d.
\]

\item \emph{The choice of weights and $\phi_s$.}
For $s\in I_n^3$ and $p\in[0,\nu_s]$, and borrowing notations from Section \eqref{sec:indices} we set
\[
 h_i(s)=4^{r_i(s)},\qquad
 \phi_s(p)=
 \begin{cases}
  1,&\#\{i:p_i>h_i(s)\}\geq2,\\
  0,&\text{otherwise}.
 \end{cases}
\]
For $p\in\Lambda$, we take
\[
 w(p)=1-d\ell(p)=1-\frac{\ell(p)}{12n},
\]
where $\ell(p)$ is the maximum number of marked edges on an increasing
path from $0$ to $p$. We count an edge if it is marked in $[0,\nu_s]$
for some $s\in I_n^3$.

Subsection~\ref{subsec:lattice-weights} gives the bounds on $w$
(Lemma~\ref{lem:marks} and \eqref{eq:weight}) and the two weight
inequalities (Lemma~\ref{lem:reflection} and \eqref{eq:drop}).
Lemmas~\ref{lem:entries} and~\ref{lem:contractions} establish the
sparsity of $B_j$ and the contractivity of $T_j$, respectively.
\end{enumerate}
\end{enumerate}
\subsection*{Organization:}

Section \eqref{sec:prelim} contains some preliminaries and introduction to weighted multishifts. Sections~\ref{sec:indices} and~\ref{sec:polynomial} give the exponents and the polynomial. Section~\ref{sec:operators} constructs the contractions. We compute the matrix entry and complete the proof in Section~\ref{sec:evaluation}.

\section{Preliminaries}\label{sec:prelim}
\begin{lemma}\label{lem:alternating-monotone}
Let $k\geq0$ be an integer and let $(x_1,\ldots,x_{2k+1})$ be a monotone sequence of real numbers. Put $x=x_1-x_2+\cdots+x_{2k+1}$. Then
\[
 x\in
 \begin{cases}
 [x_1,x_{2k+1}],&\text{if the sequence is increasing},\\
 [x_{2k+1},x_1],&\text{if the sequence is decreasing}.
 \end{cases}
\]
\end{lemma}
\begin{proof}
For $x_1\le\cdots\le x_{2k+1}$, group consecutive terms to obtain
\[
 x-x_1=\sum_{\ell=1}^k(x_{2\ell+1}-x_{2\ell})\ge0,\qquad
 x_{2k+1}-x=\sum_{\ell=1}^k(x_{2\ell}-x_{2\ell-1})\ge0.
\]
Thus $x_1\le x\le x_{2k+1}$. For a decreasing sequence, apply this to $(-x_1,\ldots,-x_{2k+1})$.
\end{proof}

We shall also use scalar-valued weighted multishifts. For the operator-valued case, see
\cite[Section~3]{GKT2019} and \cite[Section~2]{GKT2020}.
Let $\N_0=\{0,1,2,\ldots\}$, let $d\geq1$, and let
$e_1,\ldots,e_d$ be the standard coordinate vectors in $\N_0^d$.
Put $\mathcal H=\ell^2(\N_0^d)$ and let $(\delta_\gamma)_{\gamma\in\N_0^d}$
be its standard orthonormal basis.
Suppose that for all $1\leq j\leq d$ we are given scalar weights
\begin{equation}\label{eq:multicoeff}
 a_\gamma^{(j)}\in\mathbb C,\quad\text{where }\gamma\in\N_0^d,\qquad
 \sup_{\gamma\in\N_0^d}|a_\gamma^{(j)}|<\infty.
\end{equation}
The associated scalar-valued weighted multishift $\mathbf{T}=(T_1,\ldots,T_d)$
is defined as follows. For $\gamma\in\N_0^d$,
\[
 T_j\delta_\gamma:=a_\gamma^{(j)}\delta_{\gamma+e_j}.
\]
Clearly, each $T_j$ extends to a bounded linear operator on $\mathcal H$ by \eqref{eq:multicoeff}. The commutativity criterion for these operators is also
given in \cite[Section~2, equation~(2)]{GKT2020}. We record the facts needed
below. The following identities follow directly from the definition for $h=\sum_\gamma h_\gamma\delta_\gamma\in\mathcal H$.
\[
 \norm{T_jh}^2=\sum_{\gamma\in\N_0^d}
     |a_\gamma^{(j)}|^2|h_\gamma|^2,
 \qquad
 \norm{T_j}=\sup_{\gamma\in\N_0^d}|a_\gamma^{(j)}|.
\]
\begin{proposition}\label{prop:multishifts}
Let $\mathbf{T}$ be the scalar-valued weighted multishift defined above.
\begin{enumerate}
\renewcommand{\labelenumi}{(\roman{enumi})}
\item $T_j$ is a contraction if and only if $|a_{\gamma}^{(j)}|\leq 1$ for all $\gamma\in\mathbb{N}_0^d$.
\item The tuple $\mathbf{T}$ is commuting if and only if
\[
 a_{\gamma+e_j}^{(i)}a_\gamma^{(j)}
 =a_{\gamma+e_i}^{(j)}a_\gamma^{(i)}\]
 for all $\gamma\in\N_0^d,\ 1\leq i,j\leq d$.
\item Suppose that $\mathbf{T}$ is commuting. For $\gamma,\nu\in\N_0^d$ and
$m=|\nu|=\nu_1+\cdots+\nu_d$ with $m\geq1$, choose $i_1,\ldots,i_m\in\{1,\ldots,d\}$ such that
$\sum_{k=1}^m e_{i_k}=\nu$, and set
\[
 \gamma_0=\gamma,\qquad
 \gamma_k=\gamma+\sum_{\ell=1}^k e_{i_\ell}
 ,\quad\text{where }1\leq k\leq m.
\]
Writing $\mathbf{T}^\nu=T_1^{\nu_1}\cdots T_d^{\nu_d}$, we have
\[
 \mathbf{T}^\nu\delta_\gamma=
 a_{\gamma_{m-1}}^{(i_m)}\cdots a_{\gamma_0}^{(i_1)}\delta_{\gamma+\nu}.
\]
\end{enumerate}
\end{proposition}
Part~(ii) is given in \cite[Section~2, equation~(2)]{GKT2020}.
Part~(iii) follows from \cite[Proposition~2.3(iii)]{GKT2020}.

\section{Choice of the exponents}\label{sec:indices}
Fix $n\ge2$ and put $I_n=\{0,1,\ldots,n-1\}$.  For $v\in I_n$ put $\bar v=n-1-v$. Let us consider the three integers
\begin{equation}\label{eq:ranks}
 \begin{aligned}
 r_1(a,b,c)&:=n^2a+nb+c,\\
 r_2(a,b,c)&:=n^2a+n\bar b+\bar c,\\
 r_3(a,b,c)&:=n^2\bar a+nb+\bar c,
 \end{aligned}
\end{equation}
where $(a,b,c)\in I_n^3$.
\begin{lemma}\label{lem:rank-bijection}
For each $j\in\{1,2,3\}$, the map $r_j\colon I_n^3\to\{0,\ldots,n^3-1\}$ is a bijection.
\end{lemma}
\begin{proof}
For $(a,b,c)\in I_n^3$, we have $0\le n^2a+nb+c\le(n-1)(n^2+n+1)=n^3-1$.
To prove that $r_1$ is onto, fix $0\le k<n^3$. By the division algorithm, write
\[
 k=n^2a+t,\quad 0\le t<n^2,\qquad
 t=nb+c,\quad 0\le c<n.
\]
Since $0\le k<n^3$, we must have $0\le a<n$. Similarly, $0\le t<n^2$ gives $0\le b<n$. Thus $(a,b,c)\in I_n^3$ and $k=n^2a+nb+c=r_1(a,b,c)$.

To prove injectivity, suppose $n^2a+nb+c=n^2a'+nb'+c'$ for two triples in $I_n^3$. Reducing modulo $n$ gives $c\equiv c'\pmod n$. Since $c,c'\in I_n$, we have $c=c'$. Subtracting $c$ and dividing by $n$ gives $na+b=na'+b'$. Reducing once more modulo $n$ gives $b=b'$, and hence $a=a'$. This proves that $r_1$ is a bijection.

Finally, by \eqref{eq:ranks},
\[
 r_2(a,b,c)=r_1(a,\bar b,\bar c),\qquad
 r_3(a,b,c)=r_1(\bar a,b,\bar c).
\]
The maps $(a,b,c)\mapsto(a,\bar b,\bar c)$ and $(a,b,c)\mapsto(\bar a,b,\bar c)$ are each their own inverse on $I_n^3$, since $\overline{\bar v}=v$. Composing each of them with $r_1$ proves that $r_2$ and $r_3$ are bijections. This completes the proof of the lemma.
\end{proof}
For $1\le j\le3$ define
\begin{equation}\label{eq:exponents}
h_j:I_n^3\to\mathbb N,\qquad h_j(s):=4^{r_j(s)},\qquad \nu_{s,j}:=2h_j(s)+1,\qquad
 \nu_s:=(\nu_{s,1},\nu_{s,2},\nu_{s,3}).
\end{equation}
We also write $\nu_{abc}$ for $\nu_{(a,b,c)}$, where $s=(a,b,c)\in I_n^3$.

For $j\in\{1,2,3\}$ and $a,b,c\in I_n$, define the closed intervals
\[
\begin{aligned}
 J_j(a)&:=\left[\min_{v,w\in I_n}\nu_{(a,v,w),j},\
                 \max_{v,w\in I_n}\nu_{(a,v,w),j}\right],\\
 J_j(a,b)&:=\left[\min_{w\in I_n}\nu_{(a,b,w),j},\
                   \max_{w\in I_n}\nu_{(a,b,w),j}\right],\\
 J_j(a,b,c)&:=\{\nu_{(a,b,c),j}\}.
\end{aligned}
\]
For a closed interval $J=[u,v]$ with $u\le v$, put $\min J:=u$ and $\max J:=v$.
For closed bounded intervals $J,K$, write $J<K$ if $\max J<\min K$.
For a family $(J_t)_{t\in I_n}$, write $\nearrow$ if $J_0<J_1<\cdots<J_{n-1}$, and $\searrow$ if $J_{n-1}<\cdots<J_1<J_0$.

\begin{lemma}\label{lem:blocks}
For $a,b\in I_n$, the three families of intervals have the following orders as $t$ increases.
\begin{table}[H]
\centering
\(
\begin{array}{c|ccc}
 j &(J_j(t))_{t\in I_n}&(J_j(a,t))_{t\in I_n}&(J_j(a,b,t))_{t\in I_n}\\ \hline
 1 &\nearrow&\nearrow&\nearrow\\
 2 &\nearrow&\searrow&\searrow\\
 3 &\searrow&\nearrow&\searrow
\end{array}
\)
\caption{Order of the intervals as $t$ increases from $0$ to $n-1$.}
\label{tab:interval-orders}
\end{table}
In particular, the intervals in each family are pairwise disjoint.
\end{lemma}
\begin{proof}
Put $g(k)=2\cdot4^k+1$, so that $\nu_{s,j}=g(r_j(s))$. We first consider $j=1$.
As $v,w$ run through $I_n$, the minimum and maximum of $nv+w$ are $0$ and $n^2-1$. Therefore, as $g$ is increasing, we obtain
\[
\begin{aligned}
 J_1(a)&=[g(n^2a),\,g(n^2(a+1)-1)],\\
 J_1(a,b)&=[g(n^2a+nb),\,g(n^2a+n(b+1)-1)],\\
 J_1(a,b,c)&=\{g(n^2a+nb+c)\}.
\end{aligned}
\]
Thus, for $t\in I_n$ with $t<n-1$, since $g$ is strictly increasing, we have
\[
\begin{aligned}
 \max J_1(t)&=g(n^2(t+1)-1)<g(n^2(t+1))=\min J_1(t+1),\\
 \max J_1(a,t)&=g(n^2a+n(t+1)-1)<g(n^2a+n(t+1))=\min J_1(a,t+1).
\end{aligned}
\]
Also $J_1(a,b,t)<J_1(a,b,t+1)$ since $g$ is strictly increasing. This proves the first row.

By \eqref{eq:ranks} and the bijection $v\mapsto\bar v$ of $I_n$, we have
\[
\begin{aligned}
 J_2(a)&=J_1(a),       & J_3(a)&=J_1(\bar a),\\
 J_2(a,b)&=J_1(a,\bar b), & J_3(a,b)&=J_1(\bar a,b),\\
 J_2(a,b,c)&=J_1(a,\bar b,\bar c),&
 J_3(a,b,c)&=J_1(\bar a,b,\bar c).
\end{aligned}
\]
If $t<t'$, then $\bar t>\bar t'$. Applying the first row of Table~\ref{tab:interval-orders} to these identities gives the second and third rows.
\end{proof}

\begin{lemma}\label{lem:chain}
Let $s_t=(a_t,b_t,c_t)\in I_n^3$ for $1\le t\le m$. If two distinct indices $i,j\in\{1,2,3\}$ satisfy
\[
 r_i(s_1)<\cdots<r_i(s_m),\qquad
 r_j(s_1)<\cdots<r_j(s_m),
\]
then $m\le n$.
\end{lemma}
\begin{proof}
Fix $(a,b,c)\in I_n^3$. Adding the formulas in \eqref{eq:ranks} and using $v+\bar v=n-1$, we obtain
\[
\begin{aligned}
 r_1(a,b,c)+r_2(a,b,c)&=2n^2a+n^2-1,\\
 r_1(a,b,c)+r_3(a,b,c)&=2nb+(n^2+1)(n-1),\\
 r_2(a,b,c)+r_3(a,b,c)&=2\bar c+(n^2+n)(n-1).
\end{aligned}
\]
By hypothesis $r_i(s_t)+r_j(s_t)$ is strictly increasing in $t$. For $\{i,j\}=\{1,2\}$ the first identity gives $a_1<\cdots<a_m$. For $\{i,j\}=\{1,3\}$ the second gives $b_1<\cdots<b_m$. For $\{i,j\}=\{2,3\}$ the third gives $\bar c_1<\cdots<\bar c_m$. In each case we have $m$ distinct elements of $I_n$, so $m\le n$. This completes the proof of the lemma.
\end{proof}

\begingroup
\setlength{\abovedisplayskip}{8pt plus 2pt minus 4pt}
\setlength{\belowdisplayskip}{8pt plus 2pt minus 4pt}
\section{Construction of the polynomial and its norm estimate}\label{sec:polynomial}
Let $\T=\{z\in\mathbb C:|z|=1\}$. For a trigonometric polynomial
$f(z)=\sum_{\alpha\in\mathbb Z^3}c_\alpha z^\alpha$ on $\T^3$, put
$\supp f=\{\alpha\in\mathbb Z^3:c_\alpha\ne0\}$. On $\T^3$ we have
$\overline{z^\alpha}=z^{-\alpha}$.

Set $\rho=\sqrt{1-1/n}$, $\sigma=1/\sqrt n$ and $\gamma_n=\sigma\rho^{n-1}$.
For trigonometric polynomials $f,f_0,\ldots,f_{n-1}$ on $\T^3$, define
\[
 M(f):=\begin{pmatrix}\rho&\sigma f\\-\sigma\overline f&\rho\end{pmatrix},
 \qquad\ \text{and}\
 \mathcal R(f_0,\ldots,f_{n-1}):=[M(f_0)\cdots M(f_{n-1})]_{12}.
\]
Here $[A]_{12}$ denotes the entry in row $1$, column $2$ of $A$.
\begin{example}
For example, when $n=2$, multiply the first row of $M(f_0)(z)$ by the
second column of $M(f_1)(z)$ to obtain
\[
\mathcal R(f_0,f_1)(z)
=
\begin{pmatrix} \rho & \sigma f_0(z) \end{pmatrix}
\begin{pmatrix} \sigma f_1(z) \\ \rho \end{pmatrix}
=
\rho\sigma\bigl(f_0(z)+f_1(z)\bigr).
\]
\end{example}
\begin{lemma}\label{lem:single-factor}
If $\|f\|_{\infty,\T^3}\le1$, then
$\|M(f)\|_{\infty,\T^3}:=\sup_{z\in\T^3}\|M(f)(z)\|_{\mathrm{op}}\le1$.
\end{lemma}
\begin{proof}
For each $z\in\T^3$,
\[
 M(f)(z)^*M(f)(z)=(\rho^2+\sigma^2|f(z)|^2)I_2
 \le(\rho^2+\sigma^2)I_2=I_2.\qedhere
\]
\end{proof}

For $i\in I_n$, put
\[
 H_i=\sigma\begin{pmatrix}0&f_i\\-\overline{f_i}&0\end{pmatrix}.
\]
Then $M(f_i)=\rho I_2+H_i$.

\begin{lemma}\label{lem:offdiagonal-products}
Let $1\le q\le n$ and $0\le i_1<\cdots<i_q<n$. Then we have
\[
 [H_{i_1}\cdots H_{i_q}]_{12}=
 \begin{cases}
  0, & q=2k,\\[3pt]
  \displaystyle\sigma f_{i_1}\prod_{\ell=1}^{k}
        \bigl(-\sigma^2\overline{f_{i_{2\ell}}}\,f_{i_{2\ell+1}}\bigr),
       & q=2k+1.
 \end{cases}
\]
We take the convention that for $k=0$ the empty product is $1$.
\end{lemma}
\begin{proof}
For $b<c$, we get
\[
 H_bH_c=-\sigma^2
 \begin{pmatrix}f_b\overline{f_c}&0\\0&\overline{f_b}f_c\end{pmatrix}.
\]
If $q=2k$, then $(H_{i_1}H_{i_2})\cdots(H_{i_{2k-1}}H_{i_{2k}})$ is diagonal.
Hence its $(1,2)$ entry is zero.

If $q=2k+1$, write the product as
$H_{i_1}(H_{i_2}H_{i_3})\cdots(H_{i_{2k}}H_{i_{2k+1}})$.
Since each pair in parentheses is diagonal,
\begin{align*}
 [H_{i_1}\cdots H_{i_{2k+1}}]_{12}
 &= [H_{i_1}]_{12}\prod_{\ell=1}^{k}
       [H_{i_{2\ell}}H_{i_{2\ell+1}}]_{22}\\
 &=\sigma f_{i_1}\prod_{\ell=1}^{k}
       \bigl(-\sigma^2\overline{f_{i_{2\ell}}}\,f_{i_{2\ell+1}}\bigr).
       \qedhere
\end{align*}
\end{proof}

For $x\in\mathbb R$, let $\lfloor x\rfloor$ denote the greatest integer less than or equal to $x$.
Thus $\lfloor(n-1)/2\rfloor$ is the largest integer $k$ for which $2k+1\le n$.

\begin{lemma}\label{lem:product}
If $\|f_i\|_{\infty,\T^3}\le1$ for every $i\in I_n$, then
$\|\mathcal R(f_0,\ldots,f_{n-1})\|_{\infty,\T^3}\le1$. Moreover,
\begin{equation}\label{eq:word}
 \mathcal R(f_0,\ldots,f_{n-1})
 =\sum_{k=0}^{\lfloor(n-1)/2\rfloor}
 (-1)^k\sigma^{2k+1}\rho^{n-2k-1}
 \sum_{0\le i_1<\cdots<i_{2k+1}<n}
 f_{i_1}\prod_{\ell=1}^{k}
       \overline{f_{i_{2\ell}}}\,f_{i_{2\ell+1}} .
\end{equation}
In particular, the term corresponding to $k=0$ is $\gamma_n\sum_{i\in I_n}f_i$.
\end{lemma}
\begin{proof}
By Lemma~\ref{lem:single-factor}, each $M(f_i)(z)$ is a contraction. This implies that the $(1,2)$ entry of their product is a contraction.

For the sake of computation, write
$M(f_i)=\rho I_2+H_i, $ where $H_i$ is defined right before Lemma~\ref{lem:offdiagonal-products}.
We observe that
\[
 \prod_{i=0}^{n-1}(\rho I_2+H_i)
 =\rho^n I_2+
 \sum_{q=1}^{n}\rho^{n-q}
 \sum_{0\le i_1<\cdots<i_q<n} H_{i_1}\cdots H_{i_q}.
\]Taking the $(1,2)$ entry and using Lemma~\ref{lem:offdiagonal-products}, we obtain
\begin{align*}
 \mathcal R(f_0,\ldots,f_{n-1})
 &=\left[\prod_{i=0}^{n-1}(\rho I_2+H_i)\right]_{12}\\
 &=[\rho^n I_2]_{12}
   +\sum_{q=1}^{n}\rho^{n-q}
     \sum_{0\le i_1<\cdots<i_q<n}[H_{i_1}\cdots H_{i_q}]_{12}\\
 &=\sum_{k=0}^{\lfloor(n-1)/2\rfloor}\rho^{n-2k-1}
     \sum_{0\le i_1<\cdots<i_{2k+1}<n}
       [H_{i_1}\cdots H_{i_{2k+1}}]_{12}\\
 &=\sum_{k=0}^{\lfloor(n-1)/2\rfloor}
     (-1)^k\sigma^{2k+1}\rho^{n-2k-1}
     \sum_{0\le i_1<\cdots<i_{2k+1}<n}
       f_{i_1}\prod_{\ell=1}^{k}\overline{f_{i_{2\ell}}}\,f_{i_{2\ell+1}} .
\end{align*}
This completes the proof of the lemma.
\end{proof}

For $(a,b,c)\in I_n^3$ put $F_{a,b,c}(z)=z^{\nu_{abc}}$. Define successively
\begin{equation}\label{eq:three-levels}
 \begin{aligned}
 F_{a,b}&=\mathcal R(F_{a,b,0},\ldots,F_{a,b,n-1}), &&\text{where }a,b\in I_n,\\
 F_a&=\mathcal R(F_{a,0},\ldots,F_{a,n-1}), &&\text{where }a\in I_n,\\
 P_n&=\mathcal R(F_0,\ldots,F_{n-1}).
 \end{aligned}
\end{equation}
Since $|F_{a,b,c}(z)|=1$ for $z\in\T^3$, successive applications of
Lemma~\ref{lem:product} give $\|P_n\|_{\infty,\T^3}\le1$.

\begin{lemma}\label{lem:support}
Put $L=2\cdot4^{n^3-1}+1$. Then $\supp P_n\subseteq\{0,\ldots,L\}^3$.
In particular, $P_n$ is a polynomial of total degree at most $3L$ and
$\|P_n\|_{\infty,\D^3}\le1$.
\end{lemma}
\begin{proof}
Fix $j\in\{1,2,3\}$. For $\alpha=(\alpha_1,\alpha_2,\alpha_3)\in\mathbb Z^3$, $\alpha_j$ denotes the exponent of $z_j$ in $z^\alpha=z_1^{\alpha_1}z_2^{\alpha_2}z_3^{\alpha_3}$. We apply Lemma~\ref{lem:alternating-monotone} to each line of \eqref{eq:three-levels}.

\begin{claim}\label{clm:support-1}
For $a,b\in I_n$, if $\alpha\in\supp F_{a,b}$, then $\alpha_j\in J_j(a,b)$.
\end{claim}

Fix $a,b\in I_n$. By \eqref{eq:three-levels},
$F_{a,b}=\mathcal R(F_{a,b,0},\ldots,F_{a,b,n-1})$.
In \eqref{eq:word} of Lemma~\ref{lem:product}, take $f_c=F_{a,b,c}$ for $c\in I_n$.
Writing $c_1,\ldots,c_{2k+1}$ for the indices in its inner sum gives
\begin{equation}\label{eq:Fab}
 F_{a,b}
 =\sum_{k=0}^{\lfloor(n-1)/2\rfloor}
   (-1)^k\sigma^{2k+1}\rho^{n-2k-1}
   \sum_{0\le c_1<\cdots<c_{2k+1}<n}
   F_{a,b,c_1}\prod_{\ell=1}^{k}
      \overline{F_{a,b,c_{2\ell}}}\,F_{a,b,c_{2\ell+1}}.
\end{equation}
Note that we have
\[
 F_{a,b,c_1}(z)\prod_{\ell=1}^{k}
   \overline{F_{a,b,c_{2\ell}}(z)}\,F_{a,b,c_{2\ell+1}}(z)
 =z^{\,\nu_{ab c_1}+\sum_{\ell=1}^k
          (\nu_{ab c_{2\ell+1}}-\nu_{ab c_{2\ell}})}.
\]
Now take $\alpha\in\supp F_{a,b}$. Since $[z^\alpha]F_{a,b}\ne0$,
at least one tuple in \eqref{eq:Fab} has exponent $\alpha$. Fix this tuple
and put $x_\ell=(\nu_{ab c_\ell})_j$ for $1\le\ell\le 2k+1$.
Since $c_\ell\in I_n$, we have
\[
 \min_{w\in I_n}\nu_{(a,b,w),j}
 \le x_\ell=\nu_{(a,b,c_\ell),j}
 \le \max_{w\in I_n}\nu_{(a,b,w),j}.
\]
Thus $x_\ell\in J_j(a,b)$ by the definition of this interval.
Taking the $j$th coordinate of the exponent gives
\[
 \alpha_j=x_1+\sum_{\ell=1}^k(x_{2\ell+1}-x_{2\ell}).
\]
Since $c_1<\cdots<c_{2k+1}$, the $J_j(a,b,t)$ column of
Table~\ref{tab:interval-orders} gives $x_1\le\cdots\le x_{2k+1}$ for $j=1$
and $x_1\ge\cdots\ge x_{2k+1}$ for $j=2,3$.
By Lemma~\ref{lem:alternating-monotone}, $\alpha_j$ lies between
$x_1$ and $x_{2k+1}$. Both belong to $J_j(a,b)$, so $\alpha_j\in J_j(a,b)$.

\begin{claim}\label{clm:support-2}
For $a\in I_n$, if $\alpha\in\supp F_a$, then $\alpha_j\in J_j(a)$.
\end{claim}

Fix $a\in I_n$. By \eqref{eq:three-levels},
$F_a=\mathcal R(F_{a,0},\ldots,F_{a,n-1})$.
Again, by \eqref{eq:word} of Lemma~\ref{lem:product}, we have
\[
 F_a=\sum_{k=0}^{\lfloor(n-1)/2\rfloor}
    (-1)^k\sigma^{2k+1}\rho^{n-2k-1}
    \sum_{0\le b_1<\cdots<b_{2k+1}<n}
       F_{a,b_1}\prod_{r=1}^k\overline{F_{a,b_{2r}}}\,F_{a,b_{2r+1}}.
\]
For $b\in I_n$, write $d_{b,\beta}=[z^\beta]F_{a,b}$. On $\T^3$ we have
\[
 F_{a,b}(z)=\sum_{\beta\in\supp F_{a,b}}d_{b,\beta}z^\beta,
 \qquad
 \overline{F_{a,b}(z)}
   =\sum_{\beta\in\supp F_{a,b}}\overline{d_{b,\beta}}z^{-\beta}.
\]
Fix $k$ and $0\le b_1<\cdots<b_{2k+1}<n$ in the sum for $F_a$.
We choose one $\beta^\ell\in\supp F_{a,b_\ell}$ for each
$\ell=1,\ldots,2k+1$. We have
\begin{align*}
 &F_{a,b_1}(z)\prod_{r=1}^k
      \bigl(\overline{F_{a,b_{2r}}(z)}\,F_{a,b_{2r+1}}(z)\bigr)\\
 &\quad=
 \sum_{\substack{\beta^\ell\in\supp F_{a,b_\ell}\\1\le\ell\le 2k+1}}
 \left(d_{b_1,\beta^1}\prod_{r=1}^k
       \bigl(\overline{d_{b_{2r},\beta^{2r}}}\,d_{b_{2r+1},\beta^{2r+1}}\bigr)\right)
 z^{\,\beta^1+\sum_{r=1}^k(\beta^{2r+1}-\beta^{2r})}.
\end{align*}

Now let $\alpha\in\supp F_a$. Then there exist $k\in\{0,\ldots,\lfloor(n-1)/2\rfloor\}$,
indices $0\leq b_1<\cdots<b_{2k+1}<n$, and $\beta^\ell\in\supp F_{a,b_\ell}$ such that we have
\[
 \alpha=\beta^1+\sum_{r=1}^k(\beta^{2r+1}-\beta^{2r}).
\]
Write $\beta^\ell=(\beta^\ell_1,\beta^\ell_2,\beta^\ell_3)$ and put
$x_\ell=\beta^\ell_j$. Taking the $j$th coordinate in this identity gives
\[
 \alpha_j
 =\beta^1_j+\sum_{r=1}^k(\beta^{2r+1}_j-\beta^{2r}_j)
 =x_1+\sum_{r=1}^k(x_{2r+1}-x_{2r}).
\]

By Claim~\ref{clm:support-1}, $x_\ell\in J_j(a,b_\ell)$. Moreover, by the definitions of $J_j(a,b_\ell)$ and $J_j(a)$, we obtain

\[
 \min J_j(a)\le \min J_j(a,b_\ell)\le x_\ell
 \le\max J_j(a,b_\ell)\le\max J_j(a).
\]
For $j=1,3$, the $J_j(a,t)$ column of Table~\ref{tab:interval-orders}
gives $J_j(a,b_\ell)<J_j(a,b_{\ell+1})$ for $1\le\ell\le 2k$. Thus
\[
 x_\ell\le\max J_j(a,b_\ell)<\min J_j(a,b_{\ell+1})\le x_{\ell+1}.
\]
For $j=2$, the table gives $J_j(a,b_{\ell+1})<J_j(a,b_\ell)$, so
$x_{\ell+1}<x_\ell$. Therefore, applying Lemma~\ref{lem:alternating-monotone} to the monotone sequence
$(x_1,\ldots,x_{2k+1})$, we get
\[
 \alpha_j\in
 \begin{cases}
 [x_1,x_{2k+1}],&j=1,3,\\
 [x_{2k+1},x_1],&j=2.
 \end{cases}
\]
Since $x_1,x_{2k+1}\in J_j(a)$ and $J_j(a)$ is an interval, we have $\alpha_j\in J_j(a)$.

\begin{claim}\label{clm:support-3}
If $\alpha\in\supp P_n$, then $0\le\alpha_j\le L$.
\end{claim}

Take such an $\alpha$. Applying \eqref{eq:word} to $P_n=\mathcal R(F_0,\ldots,F_{n-1})$,
choose $a_1<\cdots<a_{2k+1}$ in $I_n$ and $\beta^\ell\in\supp F_{a_\ell}$ such that
\[
 \alpha_j=\beta^1_j-\beta^2_j+\cdots+\beta^{2k+1}_j,
 \qquad \beta^\ell_j\in J_j(a_\ell)
\]
by Claim~\ref{clm:support-2}. The $J_j(t)$ column of Table~\ref{tab:interval-orders} shows that the
$\beta^\ell_j$ increase for $j=1,2$ and decrease for $j=3$.
By Lemma~\ref{lem:rank-bijection},
$0\le r_j(s)\le n^3-1$, so $0\le\nu_{s,j}=2\cdot4^{r_j(s)}+1\le L$.
Hence $J_j(a_\ell)\subseteq[0,L]$. Lemma~\ref{lem:alternating-monotone} gives $0\le\alpha_j\le L$.

Applying Claim~\ref{clm:support-3} for $j=1,2,3$ gives $\supp P_n\subseteq\{0,\ldots,L\}^3$.
Thus $P_n$ is a polynomial and each monomial has degree
$\alpha_1+\alpha_2+\alpha_3\le3L$. Applying Lemma~\ref{lem:product} repeatedly, we also obtain
$\|P_n\|_{\infty,\D^3}=\|P_n\|_{\infty,\T^3}\le1$.
\end{proof}

\begin{lemma}\label{lem:signed-exponents}
The map
\[
 \begin{aligned}
  \Psi\colon\{-1,0,1\}^{I_n^3}&\longrightarrow\mathbb Z,\\
  (\epsilon_t)_{t\in I_n^3}&\longmapsto
       \sum_{t\in I_n^3}\epsilon_t\nu_{t,1}
 \end{aligned}
\]
is injective.
\end{lemma}
\begin{proof}
Put $u_q=2\cdot4^q+1$ for $0\le q<n^3$. By \eqref{eq:exponents},
$\nu_{t,1}=u_{r_1(t)}$. Since $r_1$ is a bijection by
Lemma~\ref{lem:rank-bijection}, it suffices to show that the map
\[
 (\eta_0,\ldots,\eta_{n^3-1})\longmapsto
 \sum_{q=0}^{n^3-1}\eta_q u_q,
 \qquad \eta_q\in\{-1,0,1\},
\]
is injective. Since $u_{q+1}=4u_q-3\ge3u_q$, we have $u_{q+1}-u_q\ge 2 u_q$ for $0\le q<n^3-1$. Therefore, for $0\le m<n^3$, we obtain
\[
 2\sum_{q=0}^{m-1}u_q
 \le\sum_{q=0}^{m-1}(u_{q+1}-u_q)
 =u_m-u_0<u_m.
\]
Suppose that $(\eta_0,\ldots,\eta_{n^3-1})$ and
$(\eta'_0,\ldots,\eta'_{n^3-1})$ are distinct sequences satisfying
\[
 \sum_{q=0}^{n^3-1}\eta_q u_q=\sum_{q=0}^{n^3-1}\eta'_q u_q.
\]
Let $m=\max\{q:\eta_q\ne\eta'_q\}$. Then
\[
 u_m\le|\eta_m-\eta'_m|u_m
 =\left|\sum_{q=0}^{m-1}(\eta'_q-\eta_q)u_q\right|
 \le2\sum_{q=0}^{m-1}u_q<u_m,
\]
a contradiction. This proves the lemma.
\end{proof}

\begin{lemma}\label{lem:coefficients}
For every $s\in I_n^3$ we have $[z^{\nu_s}]P_n=\gamma_n^3$.
\end{lemma}
\begin{proof}
By \eqref{eq:word} of Lemma~\ref{lem:product}, we concentrate on the terms corresponding to
$k=0$ and $k\geq 1$. Thus, by \eqref{eq:three-levels}, we can write
\[
 \begin{aligned}
  P_n&=\gamma_n\sum_{a\in I_n}F_a+R,\\
  F_a&=\gamma_n\sum_{b\in I_n}F_{a,b}+R_a,\\
  F_{a,b}&=\gamma_n\sum_{c\in I_n}F_{a,b,c}+R_{a,b},
 \end{aligned}
\]
where $R$, $R_a$ and $R_{a,b}$ consist of the terms corresponding to
$k\ge1$ in \eqref{eq:word} for the respective choices of the functions.
Substituting the second identity in the first, we obtain
\[
 P_n=\gamma_n^2\sum_{a,b\in I_n}F_{a,b}
       +\gamma_n\sum_{a\in I_n}R_a+R.
\]
Substituting the third identity in the above and using
$F_{a,b,c}(z)=z^{\nu_{abc}}$, we obtain
\begin{align*}
 P_n(z)
 &=\gamma_n^3\sum_{a,b,c\in I_n}F_{a,b,c}(z)
   +\gamma_n^2\sum_{a,b\in I_n}R_{a,b}(z)
   +\gamma_n\sum_{a\in I_n}R_a(z)+R(z)\\
 &=\gamma_n^3\sum_{t\in I_n^3}z^{\nu_t}
   +\gamma_n^2\sum_{a,b\in I_n}R_{a,b}(z)
   +\gamma_n\sum_{a\in I_n}R_a(z)+R(z).
\end{align*}
Fix $s\in I_n^3$. Since the exponents $\nu_t$ are distinct by
Lemma~\ref{lem:rank-bijection} and \eqref{eq:exponents}, it suffices to show that
\[
 [z^{\nu_s}]R_{a,b}=[z^{\nu_s}]R_a=[z^{\nu_s}]R=0
\]
for every $a,b\in I_n$.

\smallskip\noindent\textbf{Claim.} If $\alpha$ belongs to the support of
$R_{a,b}$, $R_a$ or $R$, then there exists
$(\epsilon_t)_{t\in I_n^3}\in\{-1,0,1\}^{I_n^3}$ such that
\[
 \alpha=\sum_{t\in I_n^3}\epsilon_t\nu_t,
 \qquad \sum_{t\in I_n^3}|\epsilon_t|\ge3.
\]

We consider the three remainders separately.

\smallskip\noindent\textbf{Case 1.} Let $\alpha\in\supp R_{a,b}$. By the definition of
$R_{a,b}$ and \eqref{eq:word}, there exist an integer $k\ge1$ and
$0\le c_1<\cdots<c_{2k+1}<n$ such that
\[
 \alpha=\sum_{\ell=1}^{2k+1}(-1)^{\ell-1}\nu_{ab c_\ell}.
\]
This has already been established in Claim~\ref{clm:support-1} of Lemma~\ref{lem:support}.
For $t\in I_n^3$, put
\[
 \epsilon_t=
 \begin{cases}
  (-1)^{\ell-1},&\text{if }t=(a,b,c_\ell),\quad 1\le\ell\le2k+1,\\
  0,&\text{otherwise}.
 \end{cases}
\] Since the indices
$c_1,\ldots,c_{2k+1}$ are distinct, we have
\[
 \alpha=\sum_{t\in I_n^3}\epsilon_t\nu_t,
 \qquad \sum_{t\in I_n^3}|\epsilon_t|=2k+1\ge3.
\]
The same argument, allowing $k=0$, shows that for every
$\beta\in\supp F_{a,b}$ there exists a sequence
$(\eta_0,\ldots,\eta_{n-1})\in\{-1,0,1\}^n$ such that
\[
 \beta=\sum_{c\in I_n}\eta_c\nu_{abc},
 \qquad \sum_{c\in I_n}|\eta_c|\ge1.
\]

\smallskip\noindent\textbf{Case 2.} Let $\alpha\in\supp R_a$. By the definition of
$R_a$ and \eqref{eq:word}, there exist an integer $k\ge1$,
$0\le b_1<\cdots<b_{2k+1}<n$ and
$\beta^\ell\in\supp F_{a,b_\ell}$ for $1\le\ell\le2k+1$ such that
\[
 \alpha=\beta^1+\sum_{r=1}^k(\beta^{2r+1}-\beta^{2r})
       =\sum_{\ell=1}^{2k+1}(-1)^{\ell-1}\beta^\ell.
\]
By Case~1, for each $\ell\in\{1,\ldots,2k+1\}$ there exist
$\eta^\ell_c\in\{-1,0,1\}$, $c\in I_n$, such that
\[
 \beta^\ell=\sum_{c\in I_n}\eta^\ell_c\nu_{a b_\ell c},
 \qquad \sum_{c\in I_n}|\eta^\ell_c|\ge1.
\]
Therefore,
\[
 \alpha=\sum_{\ell=1}^{2k+1}\sum_{c\in I_n}
 (-1)^{\ell-1}\eta^\ell_c\nu_{a b_\ell c}.
\]
Since $b_1<\cdots<b_{2k+1}$, the sets
$\{(a,b_\ell,c):c\in I_n\}$, $1\le\ell\le2k+1$, are pairwise disjoint.
For $(b,c)\in I_n^2$, put
\[
 \eta_{b,c}=
 \begin{cases}
  (-1)^{\ell-1}\eta^\ell_c,&\text{if }b=b_\ell,\quad 1\le\ell\le2k+1,\\
  0,&\text{otherwise}.
 \end{cases}
\]
Then
\[
 \alpha=\sum_{\ell=1}^{2k+1}\sum_{c\in I_n}\eta_{b_\ell,c}\nu_{ab_\ell c}
       =\sum_{b,c\in I_n}\eta_{b,c}\nu_{abc}.
\]
Keeping $a$ fixed, for $(a',b,c)\in I_n^3$ put
\[
 \epsilon_{(a',b,c)}=
 \begin{cases}
  \eta_{b,c},&\text{if }a'=a,\\
  0,&\text{if }a'\ne a.
 \end{cases}
\]
Then
\begin{align*}
 \sum_{t\in I_n^3}\epsilon_t\nu_t
 &=\sum_{a'\in I_n}\sum_{b,c\in I_n}\epsilon_{(a',b,c)}\nu_{a'bc}\\
 &=\sum_{b,c\in I_n}\epsilon_{(a,b,c)}\nu_{abc}\\
 &=\sum_{b,c\in I_n}\eta_{b,c}\nu_{abc}=\alpha.
\end{align*}
Moreover,
\begin{align*}
 \sum_{t\in I_n^3}|\epsilon_t|
 &=\sum_{a'\in I_n}\sum_{b,c\in I_n}|\epsilon_{(a',b,c)}|\\
 &=\sum_{b,c\in I_n}|\eta_{b,c}|\\
 &=\sum_{\ell=1}^{2k+1}\sum_{c\in I_n}|\eta^\ell_c|\\
 &\ge2k+1\ge3.
\end{align*}
Similarly, for $\beta\in\supp F_a$, allowing $k\geq0$ in the preceding
argument and using the same notation, we obtain
\[
 \beta=\sum_{b,c\in I_n}\eta_{b,c}\nu_{abc},
 \qquad
 \sum_{b,c\in I_n}|\eta_{b,c}|
 =\sum_{\ell=1}^{2k+1}\sum_{c\in I_n}|\eta^\ell_c|
 \ge2k+1\ge1,
\]
where the first inequality follows from Case~1.

\smallskip\noindent\textbf{Case 3.} Let $\alpha\in\supp R$. By the definition of
$R$ and \eqref{eq:word}, there exist an integer $k\ge1$,
$0\le a_1<\cdots<a_{2k+1}<n$ and
$\beta^\ell\in\supp F_{a_\ell}$ for $1\le\ell\le2k+1$ such that
\[
 \alpha=\beta^1+\sum_{r=1}^k(\beta^{2r+1}-\beta^{2r})
       =\sum_{\ell=1}^{2k+1}(-1)^{\ell-1}\beta^\ell.
\]
By the last assertion of Case~2, for each $\ell\in\{1,\ldots,2k+1\}$ there exists a family
$(\eta^\ell_{b,c})_{(b,c)\in I_n^2}\in\{-1,0,1\}^{I_n^2}$ such that
\[
 \beta^\ell=\sum_{b,c\in I_n}\eta^\ell_{b,c}\nu_{a_\ell bc},
 \qquad \sum_{b,c\in I_n}|\eta^\ell_{b,c}|\ge1.
\]
Therefore,
\[
 \alpha=\sum_{\ell=1}^{2k+1}\sum_{b,c\in I_n}
 (-1)^{\ell-1}\eta^\ell_{b,c}\nu_{a_\ell bc}.
\]
Since $a_1<\cdots<a_{2k+1}$, the sets
$\{(a_\ell,b,c):(b,c)\in I_n^2\}$, $1\le\ell\le2k+1$, are pairwise disjoint.
For $(a,b,c)\in I_n^3$, put
\[
 \epsilon_{(a,b,c)}=
 \begin{cases}
  (-1)^{\ell-1}\eta^\ell_{b,c},&\text{if }a=a_\ell,\quad 1\le\ell\le2k+1,\\
  0,&\text{otherwise}.
 \end{cases}
\]
Then $(\epsilon_t)_{t\in I_n^3}\in\{-1,0,1\}^{I_n^3}$ and
\begin{align*}
 \sum_{t\in I_n^3}\epsilon_t\nu_t
 &=\sum_{a\in I_n}\sum_{b,c\in I_n}\epsilon_{(a,b,c)}\nu_{abc}\\
 &=\sum_{\ell=1}^{2k+1}\sum_{b,c\in I_n}
      \epsilon_{(a_\ell,b,c)}\nu_{a_\ell bc}\\
 &=\sum_{\ell=1}^{2k+1}\sum_{b,c\in I_n}
      (-1)^{\ell-1}\eta^\ell_{b,c}\nu_{a_\ell bc}
 =\alpha.
\end{align*}
Moreover,
\begin{align*}
 \sum_{t\in I_n^3}|\epsilon_t|
 &=\sum_{a\in I_n}\sum_{b,c\in I_n}|\epsilon_{(a,b,c)}|\\
 &=\sum_{\ell=1}^{2k+1}\sum_{b,c\in I_n}|\epsilon_{(a_\ell,b,c)}|\\
 &=\sum_{\ell=1}^{2k+1}\sum_{b,c\in I_n}|\eta^\ell_{b,c}|\\
 &\ge2k+1\ge3.
\end{align*}
This completes the proof of the claim.

Now suppose that $\nu_s$ belongs to the support of $R_{a,b}$, $R_a$ or $R$.
By the claim, there exists $(\epsilon_t)_{t\in I_n^3}\in\{-1,0,1\}^{I_n^3}$ such that
\[
 \nu_s=\sum_{t\in I_n^3}\epsilon_t\nu_t,
 \qquad \sum_{t\in I_n^3}|\epsilon_t|\ge3.
\]
Taking the first coordinate gives
\[
 \sum_{t\in I_n^3}\epsilon_t\nu_{t,1}
 =\nu_{s,1}=\sum_{t\in I_n^3}\delta_{s,t}\nu_{t,1},
\]
where $\delta_{s,t}$ denotes the Kronecker delta. By the injectivity of
$\Psi$ in Lemma~\ref{lem:signed-exponents}, we have
$\epsilon_t=\delta_{s,t}$ for every $t\in I_n^3$. Consequently,
$\sum_{t\in I_n^3}|\epsilon_t|=1$, a contradiction. Hence
\[
 [z^{\nu_s}]R_{a,b}=[z^{\nu_s}]R_a=[z^{\nu_s}]R=0
 ,\qquad\text{where }a,b\in I_n.
\]
Applying the coefficient functional $[z^{\nu_s}]$ to the decomposition
of $P_n$ at the beginning of the proof, we obtain
\[
 [z^{\nu_s}]P_n=\gamma_n^3.
\]
This completes the proof of the lemma.
\end{proof}

\endgroup

\section{Construction of three commuting contractions}\label{sec:operators}
Let $L=2\cdot4^{n^3-1}+1$ and $\Lambda=\{0,\ldots,L\}^3$. For $p,q\in\N_0^3$ write
$p\le q$ if $p_i\le q_i$ for $i=1,2,3$, and let $[0,q]=\{p\in\N_0^3:p\le q\}$.
Let $e_1=(1,0,0)$, $e_2=(0,1,0)$ and $e_3=(0,0,1)$ be the standard
coordinate vectors in $\mathbb Z^3$.
An \emph{edge} of $\Lambda$ is an ordered pair $(p,p+e_j)$,
where $j\in\{1,2,3\}$ and $p,p+e_j\in\Lambda$.
We denote this edge by $p\longrightarrow p+e_j$,
with initial vertex $p$ and terminal vertex $p+e_j$.
For an edge $E:p\longrightarrow p+e_j$, the unique index $j\in\{1,2,3\}$
is called the \emph{direction index} of $E$ and is denoted by $j(E)$.
A path in $\Lambda$ is a finite sequence
$p^0,\ldots,p^m\in\Lambda$ such that $p^{t+1}-p^t\in\{e_1,e_2,e_3\}$ for
$0\le t<m$.

\begin{example}
Figure~\ref{fig:lattice-path} shows a path of length three.

\begin{figure}[H]
\centering
\begin{tikzpicture}[lattice cube]
  \latticecorners
  \draw[cube edge] (A)--(AC)--(C)--(BC)--(B)--(AB)--cycle;
  \draw[cube edge] (A)--(O)--(B) (O)--(C);
  \draw[cube edge] (AB)--(D)--(AC) (D)--(BC);
  \draw[path step] (O)--(A);
  \draw[path step] (A)--(AB);
  \draw[path step] (AB)--(D);
  \foreach \v in {O,A,AB,D} \fill[pathblue] (\v) circle[radius=1.8pt];
  \node[above right,inner sep=2pt] at (O) {$(0,0,0)$};
  \node[right=3pt] at (A) {$(1,0,0)$};
  \node[below=3pt] at (AB) {$(1,1,0)$};
  \node[above=5pt,fill=white,inner sep=1pt] at (D) {$(1,1,1)$};
  \path (O)--(A) node[pos=.65,above=3pt,fill=white,inner sep=1pt] {$e_1$};
  \path (A)--(AB) node[pos=.46,below=3pt] {$e_2$};
  \path (AB)--(D) node[pos=.48,left=3pt] {$e_3$};
\end{tikzpicture}
\caption{A path in $\Lambda$ with successive steps $e_1,e_2,e_3$.}
\label{fig:lattice-path}
\end{figure}
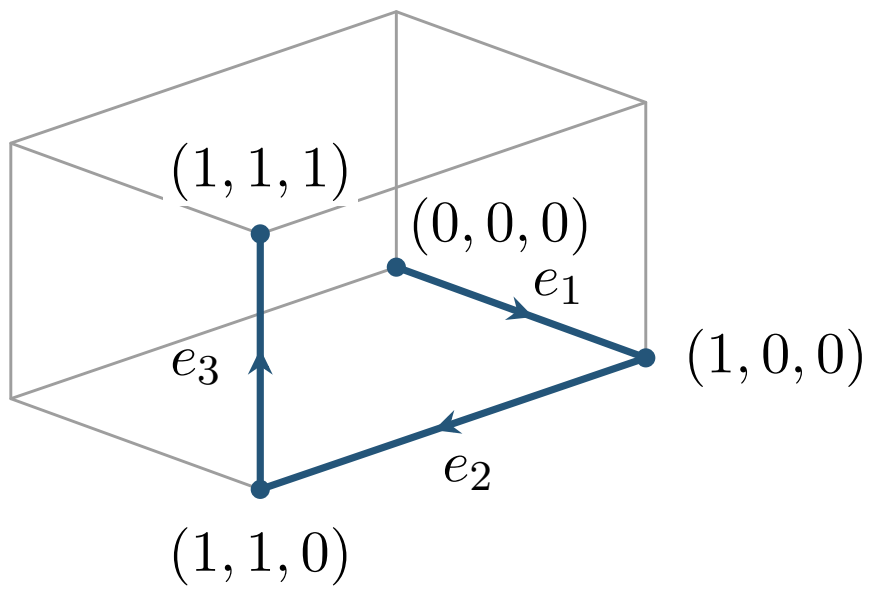
\end{example}

\subsection{The weights on the lattice}\label{subsec:lattice-weights}
Fix $s\in I_n^3$. For $p\in[0,\nu_s]$, define
\[
 \phi_s(p)=
 \begin{cases}
  1,&\#\{i:p_i>h_i(s)\}\ge2,\\
  0,&\#\{i:p_i>h_i(s)\}\le1 .
 \end{cases}
\]
In the above definition we use the convention $\#\varnothing=0$.
Thus $\phi_s(0)=0$ and $\phi_s(\nu_s)=1$.
If $p+e_j\le\nu_s$, put
$\Delta_j\phi_s(p)=\phi_s(p+e_j)-\phi_s(p)$.
We say that an edge $p\longrightarrow p+e_j$ is \emph{marked} in $[0,\nu_s]$ if $\Delta_j\phi_s(p)=1$. An edge of $\Lambda$ is marked if it is marked in some $[0,\nu_s]$.

\begin{example}
Put $h=(h_1(s),h_2(s),h_3(s))$. Since $\nu_{s,i}=2h_i(s)+1$,
the cube $h+\{0,1\}^3$ lies in $[0,\nu_s]$. Translate the path in
Figure~\ref{fig:lattice-path} by $h$. At $h+e_1$ only the first coordinate
exceeds its threshold. The step to $h+e_1+e_2$ takes the second coordinate
above its threshold as well. This is the unique edge of the translated
path that is marked in $[0,\nu_s]$. The cube has five other marked edges,
shown in Figure~\ref{fig:marked-edges}.

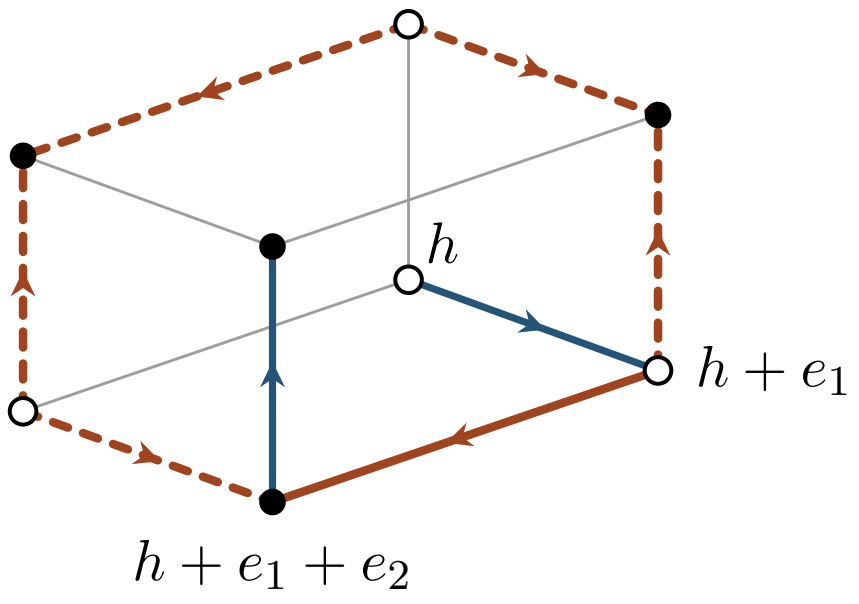
\begin{figure}[H]
\centering
\begin{tikzpicture}[lattice cube,baseline=(current bounding box.center)]
  \latticecorners
  \draw[cube edge] (A)--(O)--(B) (O)--(C);
  \draw[cube edge] (AB)--(D)--(AC) (D)--(BC);
  \foreach \start/\finish in {A/AC,B/AB,B/BC,C/AC,C/BC}
    \draw[marked step,dashed] (\start)--(\finish);
  \draw[path step] (O)--(A);
  \draw[marked step] (A)--(AB);
  \draw[path step] (AB)--(D);
  \foreach \v in {O,A,B,C}
    \draw[draw=black,fill=white,line width=.75pt] (\v) circle[radius=2.5pt];
  \foreach \v in {AB,AC,BC,D} \fill (\v) circle[radius=2.5pt];
  \node[above right,inner sep=3pt] at (O) {$h$};
  \node[right=3pt] at (A) {$h+e_1$};
  \node[below=3pt] at (AB) {$h+e_1+e_2$};
\end{tikzpicture}
\qquad
\(\begin{array}{@{}lcc@{}}
  p & \#\{i:p_i>h_i(s)\} & \phi_s(p)\\ \hline
  h               & 0 & 0\\
  h+e_1           & 1 & 0\\
  h+e_1+e_2       & 2 & 1\\
  h+e_1+e_2+e_3   & 3 & 1
\end{array}\)
\caption{The cube $h+\{0,1\}^3$. Open vertices have $\phi_s=0$ and
filled vertices have $\phi_s=1$. The translated path consists of the two
blue edges and the solid rust edge. The latter is its only marked edge in
$[0,\nu_s]$; the five dashed rust edges are also marked in $[0,\nu_s]$.}
\label{fig:marked-edges}
\end{figure}
\end{example}

\begin{lemma}\label{lem:marked-criterion}
Let $s\in I_n^3$, $1\le j\le3$, and $p\in[0,\nu_s]$ with $p+e_j\le\nu_s$. Then
\begin{equation}\label{eq:marked-criterion}
 \Delta_j\phi_s(p)=1
 \quad\Longleftrightarrow\quad
 p_j=h_j(s)\quad\text{and}\quad
 \#\{i\ne j:p_i>h_i(s)\}=1 .
\end{equation}
\end{lemma}
\begin{proof}
For $u\in[0,\nu_s]$, put
\[
 A(u)=\{i\in\{1,2,3\}:u_i>h_i(s)\}.
\]
Since $(p+e_j)_i=p_i$ for $i\ne j$, we have
\[
 A(p+e_j)\setminus\{j\}=A(p)\setminus\{j\}.
\]
Moreover, as $p_j$ and $h_j(s)$ are integers,
\[
 j\in A(p+e_j)\setminus A(p)
 \quad\Longleftrightarrow\quad
 p_j\le h_j(s)<p_j+1
 \quad\Longleftrightarrow\quad
 p_j=h_j(s).
\]
Consequently,
\begin{equation}\label{eq:threshold-count}
 \#A(p+e_j)=\#A(p)+\mathbf{1}_{\{p_j=h_j(s)\}}.
\end{equation}
By the definition of $\phi_s$,
\[
\begin{aligned}
 \Delta_j\phi_s(p)=1
 &\Longleftrightarrow \phi_s(p)=0\quad\text{and}\quad\phi_s(p+e_j)=1\\
 &\Longleftrightarrow \#A(p)\le1\quad\text{and}\quad\#A(p+e_j)\ge2\\
 &\Longleftrightarrow \#A(p)\le1\quad\text{and}\quad
   \#A(p)+\mathbf{1}_{\{p_j=h_j(s)\}}\ge2\\
 &\Longleftrightarrow \#A(p)=1\quad\text{and}\quad p_j=h_j(s),
\end{aligned}
\]
where the third equivalence follows from \eqref{eq:threshold-count}.
When $p_j=h_j(s)$, we have $j\notin A(p)$, and therefore
\[
 \#A(p)=\#\{i\ne j:p_i>h_i(s)\}.
\]
This completes the proof of \eqref{eq:marked-criterion}.
\end{proof}

\begin{lemma}\label{lem:reflection}
Let $s\in I_n^3$, $1\le j\le3$, and $p\in[0,\nu_s]$ with $p+e_j\le\nu_s$. Put $q=\nu_s-p-e_j$. If $p\longrightarrow p+e_j$ is marked in $[0,\nu_s]$, then
\[
 p_j=q_j=h_j(s),\qquad \Delta_j\phi_s(q)=1 .
\]
In particular, if $p\longrightarrow p+e_j$ is marked in
$[0,\nu_s]$, then $s$ is uniquely determined by the pair $(p,j)$,
and also by the pair $(q,j)$.\end{lemma}
\begin{proof}
Since $p\longrightarrow p+e_j$ is marked in $[0,\nu_s]$,
Lemma~\ref{lem:marked-criterion} gives
\[
 p_j=h_j(s),\qquad \#\{i\ne j:p_i>h_i(s)\}=1.
\]
We calculate the coordinates of $q=\nu_s-p-e_j$, using
$\nu_{s,i}=2h_i(s)+1$. The $j$th coordinate of $e_j$ is $1$, so
\[
 q_j=\nu_{s,j}-p_j-1
 =2h_j(s)+1-p_j-1
 =2h_j(s)-p_j=h_j(s).
\]
For $i\ne j$, the $i$th coordinate of $e_j$ is $0$, and hence
\[
 q_i=\nu_{s,i}-p_i=2h_i(s)+1-p_i.
\]
Since $p_i$ and $h_i(s)$ are integers, it follows that
\[
\begin{aligned}
 q_i>h_i(s)
 &\Longleftrightarrow 2h_i(s)+1-p_i>h_i(s)\\
 &\Longleftrightarrow p_i<h_i(s)+1\\
 &\Longleftrightarrow p_i\le h_i(s).
\end{aligned}
\]
Of the two indices $i\ne j$, exactly one satisfies $p_i>h_i(s)$;
therefore exactly one satisfies $p_i\le h_i(s)$. Consequently,
\[
 \#\{i\ne j:q_i>h_i(s)\}=1.
\]
Moreover, $q\in[0,\nu_s]$ because $p+e_j\le\nu_s$, and
$q+e_j=\nu_s-p\le\nu_s$. Thus Lemma~\ref{lem:marked-criterion}
applied at $q$ gives $\Delta_j\phi_s(q)=1$.

Finally, by Lemma~\ref{lem:rank-bijection}, the map
$s\mapsto h_j(s)=4^{r_j(s)}$ is injective. Since
$p_j=q_j=h_j(s)$, either $p$ or $q$ determines $s$ when $j$ is fixed.
\end{proof}

\begin{intermediatelemma}\label{lem:marked-edge-equivalence}
Fix a path $\mathcal P$ in $\Lambda$, and let $\mathcal E(\mathcal P)$
denote set of all marked edges of $\mathcal P$. For each
$E\in\mathcal E(\mathcal P)$, write $E:p\longrightarrow p+e_{j(E)}$,
where $j(E)$ is its direction index. Let $s(E)\in I_n^3$ be the unique
index such that $E$ is marked in $[0,\nu_{s(E)}]$, and let
$k(E)\ne j(E)$ be the unique index such that
$p_{k(E)}>h_{k(E)}(s(E))$. Define $\kappa(E)=(j(E),k(E))$ and
 \[E\sim F\quad\ \text{if and only if}\quad\kappa(E)=\kappa(F).
\]
Then $\sim$ is an equivalence relation on $\mathcal E(\mathcal P)$
with at most six equivalence classes.
\end{intermediatelemma}
\begin{proof}
The definition of a marked edge gives the existence of $s(E)$,
while Lemma~\ref{lem:reflection} gives its uniqueness. Equation
\eqref{eq:marked-criterion} gives the existence and uniqueness of
$k(E)$. Hence the map $E\mapsto\kappa(E)$ is well-defined.
This completes the proof of the lemma.
\end{proof}

\begin{figure}[htbp]
\centering
\begin{tikzpicture}[font=\small,line cap=round,line join=round,
  omitted/.style={draw=black!65,line width=1.2pt,
                  dash pattern=on 0pt off 3.5pt}]
  \foreach \shift/\panel in {0/0,6.4/1}{
    \begin{scope}[xshift=\shift cm]
      \coordinate (O) at (0,0);
      \coordinate (A) at (1.05,0);
      \coordinate (B) at (3.15,1.05);
      \coordinate (P) at (3.15,2.10);
      \draw[path step] (O)--(A);
      \draw[omitted] (A)--(2.10,0)--(2.10,1.05)--(B);
      \draw[path step] (B)--(P);
      \node[below left=1pt] at (O) {$0$};
      \node[above=2pt] at (P) {$p$};
      \node[pathblue] at (1.20,1.02) {$\mathcal P$};
      \ifnum\panel=1
        \coordinate (Q) at (4.20,2.10);
        \draw[marked step] (P)--(Q);
        \fill[markedrust] (Q) circle[radius=1.9pt];
        \node[above=2pt] at (Q) {$p+e_j$};
        \node at (2.10,-.86) {$\ell(p)+1$ marked edges};
      \else
        \node at (1.575,-.86) {$\ell(p)$ marked edges};
      \fi
      \foreach \v in {O,A,B,P} \fill[pathblue] (\v) circle[radius=1.9pt];
    \end{scope}
  }
\end{tikzpicture}
\caption{The dots represent omitted steps of $\mathcal P$, including all
$\ell(p)$ marked edges. Blue arrows denote unmarked steps. On the right,
we append the marked edge $p\longrightarrow p+e_j$, shown in rust.}
\label{fig:append-edge}
\end{figure}
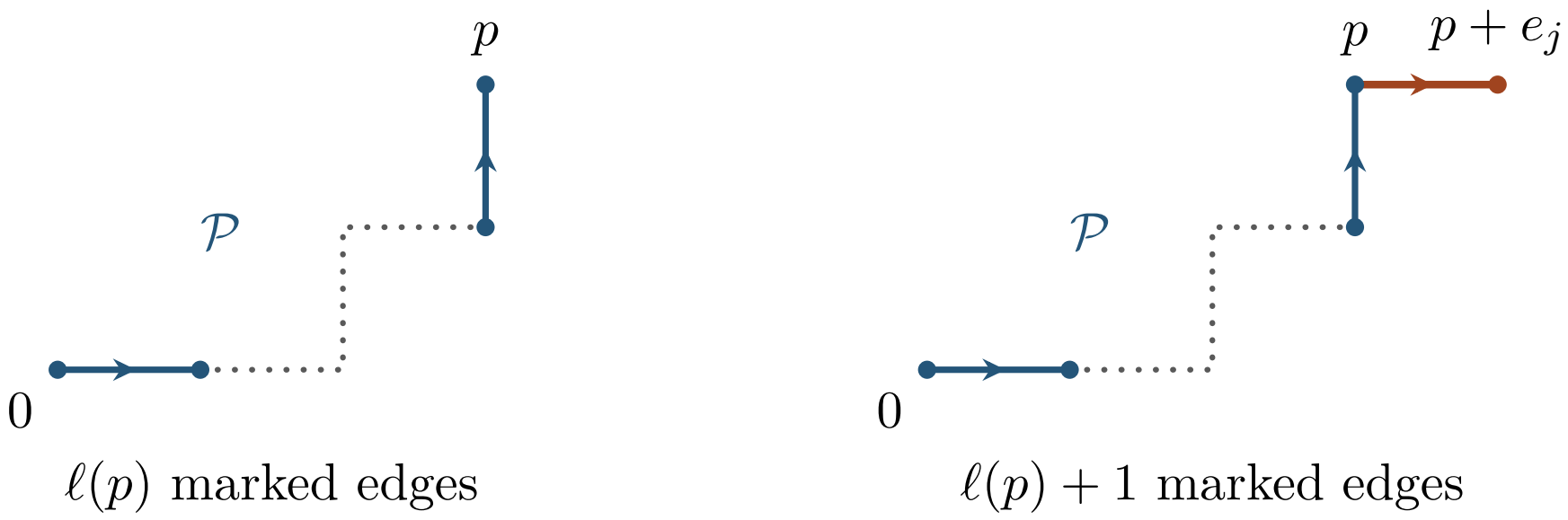

\begin{lemma}\label{lem:marks}
Every path in $\Lambda$ contains at most $6n$ marked edges.
\end{lemma}
\begin{proof}
Fix a path $\mathcal P$ in $\Lambda$. By
Lemma~\ref{lem:marked-edge-equivalence}, its marked edges fall
into at most six equivalence classes. It suffices to show that
each class contains at most $n$ edges.

Fix an ordered pair $(j,k)$ with $j,k\in\{1,2,3\}$ and $j\ne k$.
Let $m$ be the number of marked edges $E$ on $\mathcal P$ for which
$\kappa(E)=(j,k)$. If $m=0$, then $m\le n$ immediately. If $m>0$,
these edges form the equivalence class corresponding to $(j,k)$,
and each has direction $j$. List them in their order along $\mathcal P$:
\[
 E_t:p^{(t)}\longrightarrow p^{(t)}+e_j,
 \qquad 1\le t\le m.
\]
For each $t$, put $s_t=s(E_t)$, so $E_t$ is marked in
$[0,\nu_{s_t}]$. By \eqref{eq:marked-criterion}, its initial vertex
satisfies $p_j^{(t)}=h_j(s_t)$. Moreover, since $k(E_t)=k$,
the integer $p_k^{(t)}$ is strictly greater than $h_k(s_t)$.\ and it is
at most $\nu_{s_t,k}=2h_k(s_t)+1$ because $p^{(t)}\in[0,\nu_{s_t}]$.
Thus
\begin{equation}\label{eq:bands}
 p_j^{(t)}=h_j(s_t),\qquad
 h_k(s_t)+1\le p_k^{(t)}\le2h_k(s_t)+1.
\end{equation}

For $1\le t<m$, recall that  $E_t:p^{(t)}\longrightarrow p^{(t)}+e_j$ is an edge in $\mathcal P$ which increases
the $j$th coordinate by one and leaves the $k$th coordinate unchanged.
Any other intermediate edge between $E_t$ and $E_{t+1}$ can only increase coordinates.
Therefore, we obtain
\[
 p_j^{(t)}+1\le p_j^{(t+1)},\qquad
 p_k^{(t)}\le p_k^{(t+1)}.
\]
Since $p_j^{(t)}=4^{r_j(s_t)}$ by \eqref{eq:bands} and
\eqref{eq:exponents}, the strict increments of the $j$th coordinates
imply that
\[
 r_j(s_1)<\cdots<r_j(s_m).
\]
In particular, the indices $s_t$ are distinct for $1\leq t\leq m$. By
Lemma~\ref{lem:rank-bijection}, the map $r_k$ is injective, so
the values $r_k(s_t)$ are distinct as well.

For each integer $r\ge0$, put
$D_r=[4^r+1,\,2\cdot4^r+1]$. By \eqref{eq:bands} and
$h_k(s_t)=4^{r_k(s_t)}$, we have $p_k^{(t)}\in D_{r_k(s_t)}$.
Note that these intervals are disjoint and occur in increasing order of $r$,
since
\[
 \max D_r=2\cdot4^r+1<4^{r+1}+1=\min D_{r+1}.
\]
This implies that if $r_k(s_{t+1})<r_k(s_t)$, then $D_{r_k(s_{t+1})}<D_{r_k(s_t)}$,
so $p_k^{(t+1)}<p_k^{(t)}$, a contradiction. Since the values
$r_k(s_t)$ are distinct, it follows that
\[
 r_k(s_1)<\cdots<r_k(s_m).
\]
Thus both sequences $(r_j(s_t))_{t=1}^m$ and $(r_k(s_t))_{t=1}^m$
are strictly increasing. Since $j\ne k$, Lemma~\ref{lem:chain}
gives $m\le n$. Summing over all equivalence classes gives at most $6n$ marked
edges on $\mathcal P$. This completes the proof of the lemma.
\end{proof}
For $p\in\Lambda$, let $\ell(p)$ be the maximum number of marked edges on a path from $0$ to $p$. Put
\begin{equation}\label{eq:weight}
 d=\frac1{12n},\qquad w(p)=1-d\ell(p).
\end{equation}
By Lemma~\ref{lem:marks}, $0\le\ell(p)\le6n$. Thus $w(0)=1$ and $1/2\le w(p)\le1$. Let $p\in\Lambda$ and $j\in\{1,2,3\}$ be such that $p+e_j\in\Lambda$. Choose a path $\mathcal P$ from $0$ to $p$ containing exactly $\ell(p)$ marked edges. By adding the edge $p\longrightarrow p+e_j$ at the end of $\mathcal P$, we obtain a path in $\Lambda$ from $0$ to $p+e_j$ containing at least $\ell(p)$ marked edges; if the edge $p\longrightarrow p+e_j$ is marked, then the new path contains $\ell(p)+1$ marked edges (Figure~\ref{fig:append-edge}). Therefore, by the definition of $\ell$,
\[
 \ell(p+e_j)\ge\ell(p),\qquad
 \ell(p+e_j)\ge\ell(p)+1\quad\text{if }p\longrightarrow p+e_j\text{ is marked}.
\]
Consequently, whenever $p+e_j\in\Lambda$,
\begin{equation}\label{eq:drop}
 w(p)-w(p+e_j)\ge0,\qquad
 w(p)-w(p+e_j)\ge d\quad\text{if }p\longrightarrow p+e_j\text{ is marked}.
\end{equation}

\subsection{Truncated multivariable weighted shifts}
Put $\widetilde H=\ell^2(\N_0^3)$ and let $(\delta_p)_{p\in\N_0^3}$
be its standard orthonormal basis. For every $p\in\N_0^3$, put
\[
 \mathcal H_p=
 \begin{cases}
  \mathbb C\delta_p,&p\in\Lambda,\\
  \{0\},&p\notin\Lambda,
 \end{cases}
 \qquad
 H=\bigoplus_{p\in\N_0^3}\mathcal H_p\subseteq\widetilde H.
\]
Thus $H=\ell^2(\Lambda)$ is a closed subspace of $\widetilde H$ with orthonormal basis $(\delta_p)_{p\in\Lambda}$.
For $p,q\in\Lambda$ with $p\le q$, put $W(p,q):=\sqrt{w(q)/w(p)}$,
where $w$ is defined in Subsection~\ref{subsec:lattice-weights}.
By \eqref{eq:drop}, $w$ is nonincreasing along any path from $p$ to $q$,
so $0<W(p,q)\le1$. Clearly, $W(p,p)=1$, and for $p\le q\le r$ in $\Lambda$,
\[
 W(q,r)W(p,q)=\sqrt{\frac{w(r)}{w(q)}}\sqrt{\frac{w(q)}{w(p)}}=W(p,r).
\]

For $j\in\{1,2,3\}$ and $p\in\N_0^3$, define the scalar weights
\[
 a_p^{(j)}:=
 \begin{cases}
  W(p,p+e_j),&p,p+e_j\in\Lambda,\\
  0,&\text{otherwise}.
 \end{cases}
\]
Let $\mathbf{A}=(A_1,A_2,A_3)$ be the associated scalar-valued weighted
multishift on $\widetilde H$, as defined in Section~\ref{sec:prelim}.
We regard $\mathbf{A}$ as a commuting tuple of operators on $H$, as the weight vanishes if either $p$ or $p+e_j$ does not lie in $\Lambda$.
The tuple $\mathbf{A}$ is a multivariable weighted shift truncated to the cube
$\Lambda$ (see \cite[Section~3]{HartzWeightedShifts} for terminology).
For $p\in\Lambda$, we have
\[
 A_j\delta_p=
 \begin{cases}
  \sqrt{w(p+e_j)/w(p)}\,\delta_{p+e_j},&p+e_j\in\Lambda,\\
  0,&p+e_j\notin\Lambda .
 \end{cases}
\]

\begin{lemma}\label{lem:commuting-shifts}
The tuple $\mathbf{A}$ is a commuting tuple of contractions.
For $p\in\Lambda$ and $\mu\in\N_0^3$, writing
$\mathbf{A}^\mu=A_1^{\mu_1}A_2^{\mu_2}A_3^{\mu_3}$, we have
\begin{equation}\label{eq:shifts}
 \mathbf{A}^\mu\delta_p=
 \begin{cases}
  \sqrt{w(p+\mu)/w(p)}\,\delta_{p+\mu},&p+\mu\in\Lambda,\\
  0,&p+\mu\notin\Lambda.
 \end{cases}
\end{equation}
\end{lemma}
\begin{proof}
By the definition of the weights, $0\le a_p^{(j)}\le1$ for every
$p\in\N_0^3$ and $1\le j\le3$. Proposition~\ref{prop:multishifts}(i)
therefore gives $\|A_j\|\le1$.

Fix distinct $i,j\in\{1,2,3\}$ and $p\in\N_0^3$. If
$p+e_i+e_j\in\Lambda$, then $p,p+e_i,p+e_j\in\Lambda$. Moreover,
by the product identity for $W$, we have
\[
 \begin{aligned}
 a_{p+e_j}^{(i)}a_p^{(j)}
 &=W(p+e_j,p+e_i+e_j)W(p,p+e_j)\\
 &=W(p,p+e_i+e_j)\\
 &=W(p+e_i,p+e_i+e_j)W(p,p+e_i)=a_{p+e_i}^{(j)}a_p^{(i)}.
 \end{aligned}
\]
If $p+e_i+e_j\notin\Lambda$, then $a_{p+e_j}^{(i)}=0$ and
$a_{p+e_i}^{(j)}=0$, so both products are zero. Thus by
Proposition~\ref{prop:multishifts}(ii), $\mathbf{A}$ is commuting.

Fix $p\in\Lambda$ and $\mu\in\N_0^3$. For $\mu=0$,
\eqref{eq:shifts} follows from $\mathbf{A}^0\delta_p=\delta_p$ and $W(p,p)=1$.
Suppose now that $\mu\ne0$ and put $m=|\mu|=\mu_1+\mu_2+\mu_3$.
Choose $j_1,\ldots,j_m\in\{1,2,3\}$ such that
\[
 \sum_{t=1}^m e_{j_t}=\mu,\qquad
 p^0=p,\qquad p^t=p+\sum_{r=1}^t e_{j_r},\quad\text{where }1\le t\le m.
\]
By Proposition~\ref{prop:multishifts}(iii), we have
\[
 \mathbf{A}^\mu\delta_p=
 a_{p^{m-1}}^{(j_m)}\cdots a_{p^0}^{(j_1)}\delta_{p+\mu}.
\]
Assume first that $p+\mu\in\Lambda$. Since $p\le p^t\le p+\mu$
for every $0\le t\le m$, we have $p^t\in\Lambda$ for every $t$.
Consequently, $a_{p^{t-1}}^{(j_t)}=W(p^{t-1},p^t)$ for $1\le t\le m$.
By the product identity for $W$,
\begin{align*}
 \mathbf{A}^\mu\delta_p
 &=\left(\prod_{t=1}^m W(p^{t-1},p^t)\right)\delta_{p+\mu}
 =\left(\prod_{t=1}^m\sqrt{\frac{w(p^t)}{w(p^{t-1})}}\right)\delta_{p+\mu}\\
 &=W(p,p+\mu)\delta_{p+\mu}
 =\sqrt{\frac{w(p+\mu)}{w(p)}}\,\delta_{p+\mu}.
\end{align*}
If $p+\mu\notin\Lambda$, then $p^m=p+\mu\notin\Lambda$.
By the definition of the weights, $a_{p^{m-1}}^{(j_m)}=0$, so
$\mathbf{A}^\mu\delta_p=0$. This proves \eqref{eq:shifts}.
\end{proof}

\subsection{Construction of commuting block operators of Foguel type}
For an operator $C$ on $H$, write
\[
 C\delta_p=\sum_{q\in\Lambda}C_{q,p}\delta_q
 ,\qquad\text{where }p\in\Lambda,
\]
so that $C_{q,p}$ is the entry in row $q$ and column $p$.
Define $G$ on $H$ by
\begin{equation}\label{eq:G}
 G_{q,p}=
 \begin{cases}
  \displaystyle\frac{d\,\phi_s(p)}{\sqrt{w(q)w(p)}},
        &p+q=\nu_s\text{ for some }s\in I_n^3,\\[4pt]
  0,&\text{otherwise}.
 \end{cases}
\end{equation}
If $p+q=\nu_s$, then $p,q\in[0,\nu_s]$, and $\nu_{s,1}=2\cdot4^{r_1(s)}+1$ determines $s$ by Lemma~\ref{lem:rank-bijection}. The choice of $G$ gives $G_{q,0}=0$ for all $q$, while row $0$ has a nonzero entry in each column $\nu_s$.

On $K=H\oplus H$ put
\begin{equation}\label{eq:triple}
 V=\begin{pmatrix}I&0\\ G&I\end{pmatrix},\qquad
 T_j=V\begin{pmatrix} A_j&0\\0&A_j^*\end{pmatrix}V^{-1}
 ,\quad\text{where }1\le j\le3.
\end{equation}
Write $\mathbf{T}=(T_1,T_2,T_3)$. Since $\mathbf A$ is commuting, $\mathbf T$ is also a commuting tuple. Moreover, as
$V^{-1}=\left(\begin{smallmatrix}I&0\\-G&I\end{smallmatrix}\right)$, we get
\[
 T_j=\begin{pmatrix}A_j&0\\ B_j&A_j^*\end{pmatrix},
 \qquad B_j=GA_j-A_j^*G .
\]
Thus the operators $T_j$ are Foguel-type block operators associated with $\mathbf{A}$.

\begin{lemma}\label{lem:entries}
For $p,q\in\Lambda$ and $1\le j\le3$,
\begin{equation}\label{eq:B}
 (B_j)_{q,p}=
 \begin{cases}
  \displaystyle\frac{d\,\Delta_j\phi_s(p)}{\sqrt{w(q)w(p)}},
       &p+q+e_j=\nu_s\text{ for some }s\in I_n^3,\\[4pt]
  0,&\text{otherwise}.
 \end{cases}
\end{equation}
Each row and each column of $B_j$ contains at most one nonzero entry.
\end{lemma}
\begin{proof}
Fix $p,q\in\Lambda$ and $j\in\{1,2,3\}$. By the definition of $A_j$ in the preceding subsection, for $r,p\in\Lambda$ we have
\[
 (A_j)_{r,p}=
 \begin{cases}
  a_p^{(j)},&r=p+e_j,\\
  0,&\text{otherwise}.
 \end{cases}
\]
Since the weights are real, for $q,r\in\Lambda$ we have
\[
 (A_j^*)_{q,r}=\overline{(A_j)_{r,q}}=
 \begin{cases}
  a_q^{(j)},&r=q+e_j,\\
  0,&\text{otherwise}.
 \end{cases}
\]
By the formula for the entries of a product of two matrices, we obtain
\begin{align*}
 (GA_j)_{q,p}
 &=\sum_{r\in\Lambda}G_{q,r}(A_j)_{r,p}
 =\begin{cases}
    a_p^{(j)}G_{q,p+e_j},&p+e_j\in\Lambda,\\
    0,&p+e_j\notin\Lambda,
   \end{cases}\\[4pt]
 (A_j^*G)_{q,p}
 &=\sum_{r\in\Lambda}(A_j^*)_{q,r}G_{r,p}
 =\begin{cases}
    a_q^{(j)}G_{q+e_j,p},&q+e_j\in\Lambda,\\
    0,&q+e_j\notin\Lambda.
   \end{cases}
\end{align*}
By \eqref{eq:G}, we have
\[
 \begin{aligned}
 (GA_j)_{q,p}\ne0
 &\ \Longrightarrow\ G_{q,p+e_j}\ne0
 \ \Longrightarrow\ q+(p+e_j)=\nu_s
       \text{ for some }s\in I_n^3,\\
 (A_j^*G)_{q,p}\ne0
 &\ \Longrightarrow\ G_{q+e_j,p}\ne0
 \ \Longrightarrow\ (q+e_j)+p=\nu_s
       \text{ for some }s\in I_n^3.
 \end{aligned}
\]
Consequently, if $p+q+e_j\ne\nu_s$ for every $s\in I_n^3$, then
\[
 (B_j)_{q,p}=(GA_j)_{q,p}-(A_j^*G)_{q,p}=0.
\]
Suppose now that $p+q+e_j=\nu_s$ for some $s\in I_n^3$. Then
$p+e_j,q+e_j\le\nu_s$, so $p+e_j,q+e_j\in\Lambda$, and by
\eqref{eq:G} and the definition of the weights,
\[
 \begin{aligned}
 (GA_j)_{q,p}&=G_{q,p+e_j}\sqrt{\frac{w(p+e_j)}{w(p)}}
       =\frac{d\,\phi_s(p+e_j)}{\sqrt{w(q)w(p)}},\\
 (A_j^*G)_{q,p}&=\sqrt{\frac{w(q+e_j)}{w(q)}}\,G_{q+e_j,p}
       =\frac{d\,\phi_s(p)}{\sqrt{w(q)w(p)}}.
 \end{aligned}
\]
Their difference is \eqref{eq:B}.

It remains to prove the remaining assertion of our lemma.
To this end, we notice that if $(B_j)_{q,p}\ne0$, then by \eqref{eq:B} there exists $s\in I_n^3$
such that $p+q+e_j=\nu_s$ and $\Delta_j\phi_s(p)\ne0$.
Since $\phi_s$ is nondecreasing in each coordinate, we have $\Delta_j\phi_s(p)=1$. Thus the edge $p\longrightarrow p+e_j$
is marked in $[0,\nu_s]$. As $q=\nu_s-p-e_j$, Lemma~\ref{lem:reflection}
gives $p_j=q_j=h_j(s)$.

Fix $p\in\Lambda$ and suppose that $(B_j)_{q,p}\ne0$ and
$(B_j)_{q',p}\ne0$ for some $q,q'\in\Lambda$. Then there exist
$s,s'\in I_n^3$ such that
\[
 p+q+e_j=\nu_s,\qquad p+q'+e_j=\nu_{s'},\qquad
 h_j(s)=p_j=h_j(s').
\]
Since $r_j$ is injective by Lemma~\ref{lem:rank-bijection},
so is $h_j$. Hence, $s=s'$ and $q=\nu_s-p-e_j=\nu_{s'}-p-e_j=q'$.
Thus each column of $B_j$ contains at most one nonzero entry. By an exactly similar argument, one can see that each row of $B_j$ contains at most one nonzero entry. This completes the proof of the lemma.
\end{proof}

\begin{lemma}\label{lem:contractions}
For $1\le j\le3$, we have $\|T_j\|\le1$. Moreover, $\mathbf{T}^\mu=0$ whenever $|\mu|>3L$.
\end{lemma}
\begin{proof}
Fix $j\in\{1,2,3\}$. For $r\in\Lambda$, write
$u_r=(\delta_r,0)$ and $v_r=(0,\delta_r)$. These vectors form an
orthonormal basis of $K$. Let
\[
 \mathcal S_j=\{(p,q)\in\Lambda\times\Lambda:(B_j)_{q,p}\ne0\}.
\]
Fix $(p,q)\in\mathcal S_j$. By \eqref{eq:B}, there exists $s\in I_n^3$
such that $p+q+e_j=\nu_s$. Since $p,q\ge0$ coordinatewise,
\[
 0\le p\le p+e_j=\nu_s-q\le\nu_s,\qquad
 0\le q\le q+e_j=\nu_s-p\le\nu_s.
\]
Thus $p,p+e_j,q,q+e_j\in[0,\nu_s]\subseteq\Lambda$. In particular,
$\Delta_j\phi_s(p)$ is well defined and equals to $1$ by \eqref{eq:B}, since $\phi_s$ is nondecreasing in each
coordinate and takes values in $\{0,1\}$. Thus $p\longrightarrow p+e_j$
is marked in $[0,\nu_s]$. Since $q=\nu_s-(p+e_j)$,
Lemma~\ref{lem:reflection} shows that $q\longrightarrow q+e_j$
is also marked in $[0,\nu_s]$.

Put
\[
 a=a_p^{(j)}=\sqrt{\frac{w(p+e_j)}{w(p)}},\qquad
 b=a_q^{(j)}=\sqrt{\frac{w(q+e_j)}{w(q)}},\qquad
 c=\frac{d}{\sqrt{w(p)w(q)}}.
\]
By Lemma~\ref{lem:entries} and the definition of $T_j$,
\[
 T_j u_p=a u_{p+e_j}+c v_q,\qquad T_j v_{q+e_j}=b v_q.
\]

For each $(p,q)\in\mathcal S_j$, put
\[
 E_{p,q}=\operatorname{span}\{u_p,v_{q+e_j}\},\qquad
 F_{p,q}=\operatorname{span}\{u_{p+e_j},v_q\}.
\]
Thus we observe that $T_j E_{p,q}\subseteq F_{p,q}$.
With respect to the ordered orthonormal bases $(u_p,v_{q+e_j})$ and
$(u_{p+e_j},v_q)$, the matrix of $T_j\colon E_{p,q}\to F_{p,q}$ is given by
$M=\left(\begin{smallmatrix}a&0\\c&b\end{smallmatrix}\right)$.

Applying \eqref{eq:drop} to the two marked edges gives
\[
 (1-a^2)(1-b^2)
 =\frac{[w(p)-w(p+e_j)][w(q)-w(q+e_j)]}{w(p)w(q)}
 \ge c^2 .
\]
Consequently,
\[
 I-M^*M=\begin{pmatrix}1-a^2-c^2&-bc\\-bc&1-b^2\end{pmatrix},\qquad
 \det(I-M^*M)=(1-a^2)(1-b^2)-c^2\ge0 .
\]
Since $0\le a,b\le1$ and $c^2\le(1-a^2)(1-b^2)\le1-a^2$, both diagonal entries are nonnegative. Hence $I-M^*M\ge0$ and $\|M\|\le1$. Thus
\[
 \|T_j z\|\le\|z\|,
\] whenever $z\in E_{p,q}$ and $(p,q)\in\mathcal S_j.$
If $(p,q)$ and $(p',q')$ are distinct elements of $\mathcal S_j$,
then $p\ne p'$ and $q\ne q'$ by Lemma~\ref{lem:entries}. Since
$r\mapsto r+e_j$ is injective, it follows that
$E_{p,q}\perp E_{p',q'}$ and $F_{p,q}\perp F_{p',q'}$.

Put
\[
 P_j=\{p\in\Lambda:(p,q)\in\mathcal S_j\text{ for some }q\in\Lambda\},
 \qquad
 Q_j=\{q\in\Lambda:(p,q)\in\mathcal S_j\text{ for some }p\in\Lambda\}.
\]
Writing $Q_j+e_j=\{q+e_j:q\in Q_j\}$, we have the orthogonal decomposition
\[
 K=\left(\bigoplus_{(p,q)\in\mathcal S_j}E_{p,q}\right)
 \oplus\left(\bigoplus_{p\in\Lambda\setminus P_j}\mathbb C u_p\right)
 \oplus\left(\bigoplus_{t\in\Lambda\setminus(Q_j+e_j)}\mathbb C v_t\right).
\]
For $p\in\Lambda\setminus P_j$, we have $(B_j)_{q,p}=0$ for every
$q\in\Lambda$, and therefore
\[
 B_j\delta_p=\sum_{q\in\Lambda}(B_j)_{q,p}\delta_q=0.
\]
By the definition of $T_j$ and $A_j$, it follows that
\[
 T_j u_p=(A_j\delta_p,B_j\delta_p)=
 \begin{cases}
  a_p^{(j)}u_{p+e_j},&p+e_j\in\Lambda,\\
  0,&p+e_j\notin\Lambda.
 \end{cases}
\]
For $s,t\in\Lambda$, since the weights $a_s^{(j)}$ are real, we have
\[
 \langle A_j^*\delta_t,\delta_s\rangle
 =\langle\delta_t,A_j\delta_s\rangle
 =\begin{cases}
  a_s^{(j)},&s+e_j=t,\\
  0,&\text{otherwise}.
 \end{cases}
\]
Since $(\delta_s)_{s\in\Lambda}$ is an orthonormal basis of $H$,
\[
 A_j^*\delta_t
 =\sum_{s\in\Lambda}\langle A_j^*\delta_t,\delta_s\rangle\delta_s.
\]
The only possible nonzero term is the one with $s=t-e_j$.
If $t-e_j\notin\Lambda$, there is no such $s\in\Lambda$ and the sum is zero.
Thus, for $t\in\Lambda\setminus(Q_j+e_j)$, we have
\[
 T_j v_t=(0,A_j^*\delta_t)=
 \begin{cases}
  a_{t-e_j}^{(j)}v_{t-e_j},&t-e_j\in\Lambda,\\
  0,&t-e_j\notin\Lambda.
 \end{cases}
\]
Thus $\|T_j u_p\|\le1$ and $\|T_j v_t\|\le1$, since the weights
belong to $[0,1]$ by \eqref{eq:drop} and their definition.

Fix $(p',q')\in\mathcal S_j$. Then $p'\in P_j$, $q'\in Q_j$ and
$F_{p',q'}=\operatorname{span}\{u_{p'+e_j},v_{q'}\}$.
If $p\in\Lambda\setminus P_j$ and $p+e_j\in\Lambda$, then $p\ne p'$,
so $p+e_j\ne p'+e_j$. By orthonormality,
$u_{p+e_j}\perp u_{p'+e_j}$ and $u_{p+e_j}\perp v_{q'}$.
Since $T_j u_p=a_p^{(j)}u_{p+e_j}$, it follows that
$T_j u_p\perp F_{p',q'}$. If $p+e_j\notin\Lambda$, then $T_j u_p=0$.

Similarly, if $t\in\Lambda\setminus(Q_j+e_j)$ and $t-e_j\in\Lambda$,
then $t-e_j\ne q'$.
Thus $v_{t-e_j}\perp v_{q'}$ and $v_{t-e_j}\perp u_{p'+e_j}$.
Since $T_j v_t=a_{t-e_j}^{(j)}v_{t-e_j}$, we have
$T_j v_t\perp F_{p',q'}$. If $t-e_j\notin\Lambda$, then $T_j v_t=0$.
Consequently, each of the vectors $T_j u_p$ and $T_j v_t$ above is
orthogonal to every $F_{p',q'}$ with $(p',q')\in\mathcal S_j$.
Moreover, the nonzero vectors $T_j u_p$
are mutually orthogonal, since $p\mapsto p+e_j$ is injective and
the nonzero vectors $T_j v_t$ are mutually orthogonal, since
$t\mapsto t-e_j$ is injective. Finally, it is easy to see that $T_j u_p\perp T_j v_t$ for
all these $p,t$ as well.

Now let $z\in K$. There exist
$z_{p,q}\in E_{p,q}$ and scalars $\alpha_p,\beta_t\in\mathbb C$ such that we have an orthogonal decomposition
\[
 z=\sum_{(p,q)\in\mathcal S_j}z_{p,q}
   +\sum_{p\in\Lambda\setminus P_j}\alpha_p u_p
   +\sum_{t\in\Lambda\setminus(Q_j+e_j)}\beta_t v_t.
\]
Using the orthogonality of the images of these summands and the
estimates above, we obtain
\begin{align*}
 \|T_j z\|^2
 &=\sum_{(p,q)\in\mathcal S_j}\|T_j z_{p,q}\|^2
   +\sum_{p\in\Lambda\setminus P_j}|\alpha_p|^2\|T_j u_p\|^2
   +\sum_{t\in\Lambda\setminus(Q_j+e_j)}|\beta_t|^2\|T_j v_t\|^2\\
 &\le\sum_{(p,q)\in\mathcal S_j}\|z_{p,q}\|^2
   +\sum_{p\in\Lambda\setminus P_j}|\alpha_p|^2
   +\sum_{t\in\Lambda\setminus(Q_j+e_j)}|\beta_t|^2\\
 &=\|z\|^2.
\end{align*}
This proves that $\|T_j\|\le1$.

If $|\mu|>3L$, some $\mu_j>L$. Then $p+\mu\notin\Lambda$ for every $p\in\Lambda$, so $\mathbf{A}^\mu=0$ by \eqref{eq:shifts}. It follows from \eqref{eq:triple} that $\mathbf{T}^\mu=0.$
\end{proof}

\section{Evaluation on two basis vectors}\label{sec:evaluation}
Let $K=H\oplus H$ be the space in \eqref{eq:triple}. Put
$x=(\delta_0,0)$ and $y=(0,\delta_0)$. 
\begin{lemma}\label{lem:moment}
For each $\mu\in\N_0^3$,
\begin{equation}\label{eq:moment}
 \langle \mathbf{T}^\mu x,y\rangle=
 \begin{cases}
 d,&\mu=\nu_s\text{ for some }s\in I_n^3,\\
 0,&\text{otherwise}.
 \end{cases}
\end{equation}
\end{lemma}
\begin{proof}
We compute the $0$-th column and $0$-th row of $G$. For $s\in I_n^3$, we have $\phi_s(0)=0$ and $\phi_s(\nu_s)=1$. Substituting $p=0$ and then $q=0$ in \eqref{eq:G}, and using $w(0)=1$, gives
\[
 G_{q,0}=0,\qquad
 G_{0,p}=
 \begin{cases}
 d/\sqrt{w(p)},&p=\nu_s\text{ for some }s\in I_n^3,\\
 0,&\text{otherwise}
 \end{cases}
,
\]
where $p,q\in\Lambda$.
In particular, $G\delta_0=0$, so $V^{-1}x=x$. By \eqref{eq:triple},
\[
 \mathbf{T}^\mu x
 =V\begin{pmatrix}\mathbf{A}^\mu&0\\0&(\mathbf{A}^\mu)^*\end{pmatrix}\binom{\delta_0}{0}
 =\binom{\mathbf{A}^\mu\delta_0}{G\mathbf{A}^\mu\delta_0}.
\]
If $\mu\notin\Lambda$, then $\mathbf{A}^\mu\delta_0=0$ by \eqref{eq:shifts}. If $\mu\in\Lambda$, the same formula gives $\mathbf{A}^\mu\delta_0=\sqrt{w(\mu)}\,\delta_\mu$. Thus
\[
 \langle \mathbf{T}^\mu x,y\rangle
 =\sqrt{w(\mu)}\,G_{0,\mu},\qquad\text{where }\mu\in\Lambda.
\]
The result follows from the formula for $G_{0,p}$.
\end{proof}
\begin{proof}[Proof of Theorem~\ref{thm:main}]
Write $P_n(z)=\sum_\mu c_\mu z^\mu$. The exponents $\nu_s$ are distinct by Lemma~\ref{lem:rank-bijection} and \eqref{eq:exponents}. Hence Lemmas~\ref{lem:moment} and~\ref{lem:coefficients} give
\[
 \begin{aligned}
 \langle P_n(\mathbf{T})x,y\rangle
 &=\sum_\mu c_\mu\langle \mathbf{T}^\mu x,y\rangle
   =d\sum_{s\in I_n^3}c_{\nu_s}
   =d\,n^3\gamma_n^3\\
 &=\frac{\sqrt n}{12}
       \left(1-\frac1n\right)^{3(n-1)/2}.
 \end{aligned}
\]
Since $(1-1/n)^{n-1}=(1+1/(n-1))^{-(n-1)}\ge e^{-1}$ and $\|x\|=\|y\|=1$, we have
\[
 \|P_n(\mathbf{T})\|\ge |\langle P_n(\mathbf{T})x,y\rangle|\ge\frac{\sqrt n}{12e^{3/2}}.
\]
By Lemma~\ref{lem:support}, $\|P_n\|_{\infty,\D^3}\le1$ and $\deg P_n\le 3L=6\cdot4^{n^3-1}+3$. This completes the proof of the theorem.
\end{proof}

\section*{Acknowledgements}
The author acknowledges the support of the Prime Minister Early Career Research Grant (ANRF/ECRG/2024/000699/PMS), and the ANRF-MATRICS grant ANRF/ARGM/2025/000895/MTR.

\section*{Declaration on the use of artificial intelligence}

The present work is the culmination of almost four months of
mathematical discussions with ChatGPT (OpenAI). In September 2026,
with the assistance of GPT-6 Astra, the author obtained a
counterexample showing that the matrix-valued von Neumann
inequality for four commuting contractions cannot hold with any
uniform finite constant. The author also used GPT-6.1 Plus for
mathematical discussions, brainstorming, and \LaTeX{} preparation.

The author initiated the investigation of the matrix-valued
von Neumann inequality in four variables and proposed looking for
counterexamples involving commuting tuples of nilpotent contractions.
Motivated by Pisier's construction of a polynomially bounded operator
which is not completely polynomially bounded, the author suggested
using Pauli matrices and matrices satisfying the canonical
anticommutation relations (CAR) as coefficients of the
matrix-valued polynomials. Following these suggestions, ChatGPT
provided substantial assistance with the explicit construction of
the commuting quadruples of contractions and the corresponding
matrix-valued polynomials.

The arguments and estimates were refined and corrected through
repeated discussions. The author examined the proofs line by line
and suggested several simplifications and improvements in their
presentation. In particular, the author observed that the commuting
tuples of contractions arising in the construction could be
realized as operator-valued multishifts, which simplified several
arguments and led to a more transparent presentation of the proof.
The resulting manuscript will be made publicly available separately.

Subsequently, when GPT-6.2 Astra became available, the author
provided ChatGPT with the aforementioned manuscript and directed
the investigation towards the scalar von Neumann inequality for
three commuting contractions. In the course of these discussions,
ChatGPT proposed the main construction underlying the proof of
Theorem~\ref{thm:main} and the construction of the polynomial $P_n$ using products
of $2\times2$ matrices. The author identified the construction using the Rudin--Shapiro iteration, which gives a more intuitive and substantially easier construction of the polynomial.

The author actively participated in developing and refining the
arguments, suggested alternative derivations of several steps,
and substantially revised the exposition and presentation of the
proof. The author took help from GPT-6.3 Astra for \LaTeX{} preparation. 

The author has personally verified the proof of the main result
in its entirety and takes full responsibility for the mathematical
content and accuracy of the present article.

\end{document}